\pdfoutput=1
\documentclass[11pt,a4paper,reqno]{amsart}
\usepackage[paper=a4paper,textwidth=150mm,textheight=234mm,centering,
headheight=14pt,headsep=15pt,footskip=25pt]{geometry}
\usepackage{amsmath,amssymb,amsthm}
\usepackage{tikz}
\usepackage{colortbl}
\definecolor{newcase}{rgb}{0.78,0.92,0.78}
\usepackage[unicode,hidelinks,bookmarksnumbered=true]{hyperref}
\hypersetup{pdftitle={A solution of Ulam's Problem 115 on minimal homeomorphisms of Euclidean spaces},
pdfauthor={Adrian Myszkowski},
pdfsubject={Minimal homeomorphisms of Euclidean spaces, punctured spheres and punctured real projective spaces},
pdfkeywords={Ulam's problem, Scottish Book, minimal homeomorphism, dense orbit, punctured sphere, real projective space, approximation by conjugation}}
\newtheorem{theorem}{Theorem}[section]
\newtheorem{proposition}[theorem]{Proposition}
\newtheorem{lemma}[theorem]{Lemma}
\newtheorem{corollary}[theorem]{Corollary}
\newtheorem*{thma}{Theorem A}
\newtheorem*{thmb}{Theorem B}
\newtheorem*{problem}{Problem}
\theoremstyle{definition}
\newtheorem{definition}[theorem]{Definition}
\newtheorem{example}[theorem]{Example}
\theoremstyle{remark}
\newtheorem{remark}[theorem]{Remark}
\numberwithin{equation}{section}
\DeclareMathOperator{\diam}{diam}
\DeclareMathOperator{\dist}{dist}
\DeclareMathOperator{\Fix}{Fix}
\DeclareMathOperator{\Rea}{Re}
\DeclareMathOperator{\Ima}{Im}
\newcommand{\Z}{\mathbb Z}
\newcommand{\Q}{\mathbb Q}
\newcommand{\R}{\mathbb R}
\newcommand{\C}{\mathbb C}
\newcommand{\N}{\mathbb N}
\newcommand{\RP}{\mathbb R P}
\newcommand{\HH}{\mathcal H}
\newcommand{\id}{\mathrm{id}}
\newcommand{\ii}{\mathrm i}
\newcommand{\ee}{\mathrm e}
\newcommand{\orb}{O}
\newcommand{\proj}{p}
\newcommand{\eps}{\varepsilon}
\newcommand{\norm}[1]{\lVert #1\rVert}
\newcommand{\nrm}{\nu}
\newcommand{\step}[1]{\medskip\noindent\emph{#1}}
\newcommand{\doilink}[1]{\href{https://doi.org/#1}{\textup{doi:\,#1}}}
\newcommand{\arxivlink}[1]{\href{https://arxiv.org/abs/#1}{\textup{arXiv:\,#1}}}
\begin{document}
\title[Ulam's problem and minimal homeomorphisms]{A solution of Ulam's Problem 115\\
on minimal homeomorphisms of Euclidean spaces}
\author{Adrian Myszkowski}
\email{adrianmyszkowski1@gmail.com}

\begin{abstract}
A homeomorphism is minimal if the full orbit of every point is dense.
We prove that for every $d\ge3$ both $\R^d$ and $\R^d\setminus\{0\}$
admit minimal homeomorphisms. This answers the two questions stated
by J.~Franks in his commentary on Ulam's Problem~115 of the Scottish
Book. More generally, on $\R^d$, $S^d$ and $\RP^d$ with $d\ge3$ one
can prescribe any nonempty finite set as the set of fixed points of
a homeomorphism isotopic to the identity, with all remaining orbits
dense.
We also show that for each of the three spaces in dimension at least
three the complement of a nonempty countable set admits a minimal
homeomorphism if and only if the set is closed or dense.
\end{abstract}
\maketitle
\markboth{Adrian Myszkowski}{Ulam's problem and minimal homeomorphisms}

\section{Introduction}

In this paper we consider Problem~115 of the Scottish Book, the
collection of problems written down by the mathematicians of Lw\'ow
in the years 1935--1941. The problem was posed by S.~Ulam in the
mid-1930s. The original entry, written in Polish, can be found in
the manuscript of the Book \cite[p.~50]{Manuscript}. In the English
edition of the Book \cite[p.~33]{Ulam} the problem reads as follows.

\begin{quote}
\emph{Does there exist a homeomorphism of the Euclidean space $R_n$
with the following property? There exists a point $p$ for which the
sequence of points $h^n(p)$ is everywhere dense in the whole space.
Can one even demand that all points except one should have this
property? For a plane such a homeomorphism (with the desired
property only for certain points) was found by Besicovitch.}
\end{quote}

The first question has a positive answer in every dimension
$d\ge2$. For the plane the example mentioned by Ulam was published
by A.~S.~Besicovitch \cite{Bes} in 1937. In the general case
homeomorphisms of $\R^d$ with a dense orbit are provided by
the work of J.~C.~Oxtoby and S.~Ulam \cite{OU} and of V.~S.~Prasad
\cite{Prasad} on ergodic measure-preserving homeomorphisms (see
\cite[pp.~473--474]{AP} and the commentary of Oxtoby in
\cite[pp.~207--208]{Book}).

The second question of Ulam is the subject of this paper. In order
to state it precisely we recall the basic definitions. Let $f\colon X\to X$ be a homeomorphism of a nonempty topological
space $X$. For $x\in X$ the sets
\[
 \orb_f^+(x)=\{f^n(x)\colon n\in\N_0\}\qquad\text{and}\qquad
 \orb_f(x)=\{f^n(x)\colon n\in\Z\},
\]
where $\N_0=\{0,1,2,\ldots\}$, are called the \emph{forward orbit}
and the \emph{orbit} of $x$, respectively. Thus by an orbit we
always mean a full orbit. The homeomorphism $f$ is called
\emph{minimal} if the orbit of every point is dense in $X$.
Equivalently, $X$ is the only nonempty closed set $D\subseteq X$
with $f(D)=D$ (see Lemma~\ref{le:minimal}).

In these terms the second question of Ulam was formulated by
J.~Franks, who states Ulam's problem in \cite[p.~457]{Franks} as
the question whether there exists a homeomorphism of $\R^n$, or of
$\R^n$ with a single point omitted, which has every complete orbit
dense (see also his commentary in \cite[p.~208]{Book}). Thus the
problem reads as follows.

\begin{problem}
Do there exist minimal homeomorphisms of the spaces
\begin{equation}\label{eq:ulam}
                     \R^d \qquad\text{and}\qquad \R^d\setminus\{0\}\,?
\end{equation}
\end{problem}

Minimal homeomorphisms are among the basic objects of topological
dynamics, and the question which spaces admit them has been studied
by many authors. We describe their results in
Section~\ref{sec:previous}. In dimensions one and two the answer to
both questions in \eqref{eq:ulam} is negative, while for $d\ge3$ both
questions have remained open (see \cite[p.~208]{Book} and
\cite{HS}).

The aim of this paper is to solve this problem. We give a positive
answer to both questions in every dimension $d\ge3$. Moreover, we
describe the finite and the countable sets which can be removed from
a Euclidean space, a sphere or a real projective space so that the
complement admits a minimal homeomorphism.

\subsection{Previous results}\label{sec:previous}
In dimension one both answers are negative for elementary reasons
(see Lemma~\ref{le:dimone}). For the plane, B.~L.~Brechner and
R.~D.~Mauldin \cite[Theorem~5]{BM} proved in 1975 that there is no
homeomorphism of the plane such that the orbit of each point is
dense.

The plane with one point removed turned out to be much more
difficult. M.~Handel \cite[Theorem~0.1]{Handel} proved in 1992 that
an orientation-preserving homeomorphism of $S^2$ with a dense orbit
and a finite set of fixed points of cardinality at least three has
infinitely many periodic points. In 1997 P.~Le Calvez and
J.-C.~Yoccoz (Fields medallist, 1994) proved in \cite{LCY} that the
sphere $S^2$ with a finite set of points removed admits no minimal
homeomorphism (see Theorem~\ref{th:LCY}). Their proof is based on
a theorem on the fixed point index of the iterates of a planar
homeomorphism at a fixed point. Another proof, using the Conley
index, was given in 1999 by J.~Franks \cite[Theorem~3.2]{Franks}.
An exposition of these results was given in 2001 by G.~Graff
\cite{Graff} (see also the book of J.~Jezierski and
W.~Marzantowicz \cite[Section~7.3.3]{JM}).

In higher dimensions the following results are known. In 1977
A.~Fathi and M.~R.~Herman \cite{FH} constructed minimal
diffeomorphisms of all odd-dimensional spheres, in particular of
$S^3$ (see Theorem~\ref{th:FH}). On the other hand, a sphere of even
dimension admits no minimal homeomorphism (see
Lemma~\ref{le:evencompact}). For the space $\R^3$,
L.~Hern\'andez-Corbato, P.~Le Calvez and F.~R.~Ruiz del Portal
\cite[Corollary~1.4]{HLR} proved in 2013 that there are no
orientation-reversing minimal homeomorphisms. Their proof uses
restrictions on the fixed point indices of the iterates of
a homeomorphism at a fixed point which is isolated as an invariant
set. Let us mention that without this assumption there are no such
restrictions for orientation-reversing homeomorphisms of $\R^m$,
$m\ge3$, apart from the congruences of Dold, as was shown in 2025 by
G.~Graff and P.~Top\'or \cite{GT}. The problem
\eqref{eq:ulam} is also discussed in the recent paper of R.~Hric and
\v{L}.~Snoha \cite{HS}.

Let us emphasize that minimality is understood here in terms of
full orbits. M.~Barge and J.~Kennedy
\cite[pp.~635 and~641, Problem~6]{BK} asked whether there is
a homeomorphism of $\R^d$, $d\ge3$, for which every forward orbit is
dense. The answer to this question is negative, and the same holds
for every noncompact locally compact Hausdorff space, cf.\ a theorem of
W.~H.~Gottschalk \cite[Theorem~B]{Gott}. We recall the short
argument in Proposition~\ref{pr:forward}.

\subsection{Main results}
Let $\Fix(f)=\{x\in X\colon f(x)=x\}$ denote the set of fixed points
of $f$. Recall that for homeomorphisms $g$ and $f$ of a space $M$ an
\emph{isotopy} from $g$ to $f$ is a continuous map
$H\colon M\times[0,1]\to M$ such that for every $t\in[0,1]$ the map
$f_t(x)=H(x,t)$ is a homeomorphism of $M$, and $f_0=g$, $f_1=f$. The
isotopy is \emph{relative to $A$} if $f_t|_A=g|_A$ for all $t$. We
denote by $S^d$ the unit sphere in $\R^{d+1}$ and by $\RP^d$ the real
projective space of dimension $d$.

\begin{thma}
Let $d\ge3$ and let $M$ be one of the spaces $\R^d$, $S^d$, $\RP^d$.
Let $A$ be a finite subset of $M$, possibly empty if $M=\R^d$ and
nonempty otherwise. Then there is a homeomorphism $f$ of $M$,
isotopic to the identity relative to $A$, such that
\begin{equation}\label{eq:main}
        \Fix(f)=A\qquad\text{and}\qquad
        \overline{\orb_f(x)}=M\quad\text{for every }x\in M\setminus A .
\end{equation}
\end{thma}

Notice that the restriction of $f$ to $M\setminus A$ is a minimal
homeomorphism of $M\setminus A$. Taking $M=\R^d$ with
$A=\varnothing$ and with $A=\{0\}$ we obtain the answer to both
questions in \eqref{eq:ulam}.

\begin{corollary}\label{co:ulam}
For every $d\ge3$ the spaces $\R^d$ and $\R^d\setminus\{0\}$ admit
minimal homeomorphisms. Moreover, there is a homeomorphism of
$\R^d$ with exactly one fixed point such that the orbits of all
other points are dense in $\R^d$.
\end{corollary}

The second statement corresponds to the original formulation of
Ulam. The homeomorphisms of Theorem~A are isotopic to the
identity. Hence they preserve the orientation whenever $M$ is
orientable, that is, for $M=\R^d$, for $M=S^d$ and for $M=\RP^d$
with $d$ odd. For $\R^3$ this is consistent with the result of
\cite{HLR} quoted above.

The three spaces in Theorem~A are closely related. For
$a\in A\subseteq S^d$ the stereographic projection $\pi_a$ from the
point $a$ gives
\begin{equation}\label{eq:stereo}
        S^d\setminus A\ \cong\
        \R^d\setminus\pi_a(A\setminus\{a\}).
\end{equation}
Thus the two spaces in \eqref{eq:ulam} are the sphere with one and
with two points removed, respectively. A homeomorphism of $\RP^d$
will be obtained from a homeomorphism of $S^d$ which commutes with
the antipodal map $x\mapsto-x$. Each point removed from the
projective space corresponds to a pair of antipodal points of the
sphere.

Combining Theorem~A with the results quoted above we obtain
a complete answer for finite sets in all dimensions
(Theorem~\ref{th:table}). It is presented in Table~\ref{tab:finite},
where $\#A$ denotes the cardinality of $A$. The entries of the table
have three sources.
\begin{enumerate}
\item[\rm (1)] The entries in bold on a green background are the
results of this paper. They follow from Theorem~A.
\item[\rm (2)] The entries with a reference are known theorems: of
Brechner and Mauldin \cite{BM} for the plane, of Le Calvez and Yoccoz
\cite{LCY} for the sphere $S^2$ with a nonempty finite set removed,
in particular for the plane with one point removed
(Theorem~\ref{th:LCY}), and of Fathi and Herman \cite{FH} for the
spheres and the projective spaces of odd dimension $d\ge3$
(Theorem~\ref{th:FH}).
\item[\rm (3)] The entries without a reference are elementary or
follow from (2). For $d=1$ the spaces $S^1$ and $\RP^1$ are circles,
on which an irrational rotation is minimal, and the remaining spaces
are disjoint unions of open intervals (Lemma~\ref{le:dimone}). For
even $d$ the manifolds $S^d$ and $\RP^d$ admit no minimal
homeomorphism by an argument using the degree of a map
(Lemma~\ref{le:evencompact}). The punctured projective plane is
reduced to the theorem of Le Calvez and Yoccoz
(Lemma~\ref{le:rp2}).
\end{enumerate}

\begin{table}[!ht]
\caption{Existence of a minimal homeomorphism of $M\setminus A$ for
a finite set $A$. The entries on the green background are the results
of this paper. The proofs of the remaining entries are given in
Section~\ref{sec:table}.}\label{tab:finite}
\centering
\renewcommand{\arraystretch}{1.25}
\begin{tabular}{l@{\qquad}c@{\qquad}c@{\qquad}c@{\qquad}c}
\hline
space & $d=1$ & $d=2$ & $d\ge3$ odd & $d\ge4$ even\\ \hline
$\R^d$ & no & no \cite{BM} & \cellcolor{newcase}\textbf{yes} & \cellcolor{newcase}\textbf{yes}\\
$\R^d\setminus\{0\}$ & no & no \cite{LCY} & \cellcolor{newcase}\textbf{yes} & \cellcolor{newcase}\textbf{yes}\\
$S^d$ & yes & no & yes \cite{FH} & no\\
$S^d\setminus A$, $1\le\#A<\infty$ & no & no \cite{LCY}
          & \cellcolor{newcase}\textbf{yes} & \cellcolor{newcase}\textbf{yes}\\
$\RP^d$ & yes & no & yes \cite{FH} & no\\
$\RP^d\setminus A$, $1\le\#A<\infty$ & no & no
          & \cellcolor{newcase}\textbf{yes} & \cellcolor{newcase}\textbf{yes}\\ \hline
\end{tabular}
\end{table}

In particular, a single puncture changes the answer for $S^4$ and
for $\RP^4$. For infinite sets the position of the removed points
also matters. The second main result describes the countable sets.
We include finite sets among countable sets.

\begin{thmb}
Let $M$ be one of the spaces $\R^d$, $S^d$, $\RP^d$ and let
$A\subseteq M$ be a nonempty countable set.
\begin{enumerate}
\item[\rm (i)] If $d=1$, then $M\setminus A$ admits a minimal
homeomorphism if and only if $A$ is dense in $M$.
\item[\rm (ii)] If $d\ge3$, then $M\setminus A$ admits a minimal
homeomorphism if and only if $A$ is closed or dense in $M$.
\end{enumerate}
Moreover, if $d\ge3$ and $A$ is closed, then there is
a homeomorphism $f$ of $M$, isotopic to the identity relative to
$A$, which satisfies \eqref{eq:main}.
\end{thmb}

In dimension two we consider in this paper only finite sets, as in
Table~\ref{tab:finite}.

\begin{example}\label{ex:sequence}
Let $d\ge3$ and $A=\{(1/n,0,\ldots,0)\colon n\ge1\}\subseteq\R^d$.
The set $A$ is neither closed nor dense, so $\R^d\setminus A$ admits
no minimal homeomorphism. Indeed, the origin is the only point of
$\R^d\setminus A$ without a compact neighbourhood, so it is fixed by
every homeomorphism of this space. If we remove the origin as well,
the removed set becomes closed and its complement admits a minimal
homeomorphism. The space $\R^d\setminus\Q^d$ also admits one,
although no point of this space has a compact neighbourhood.
\end{example}

The set of fixed points in \eqref{eq:main} need not be countable.
For instance, in $\R^d$ we can take for $A$ any closed subset of an
affine subspace of dimension $d-2$ (Corollary~\ref{co:affine}). In
$\R^3$ one may fix all points of a line.

\subsection{Idea of the proof}
Consider the second space in \eqref{eq:ulam}, that is, the sphere
$S^d$ with two points removed. We first construct a homeomorphism
$F$ of $S^d$ which fixes the two points and is an irrational
rotation on a great circle $C$. The closure of every orbit, except
for the two fixed points, contains $C$. Hence every such orbit
visits every open set which meets $C$.

Let $U$ be any nonempty open set. If $\psi$ is a homeomorphism
fixing the two points and moving a point $e\in C$ into $U$, then
every orbit of the conjugate $\psi F\psi^{-1}$, except for the two
fixed points, visits $U$. The difficulty is to keep this conjugate
close to $F$, even if $U$ is far from $C$.

To this end we join $e$ to a point $y\in U$ by an arc $J$. In our
construction the arcs $F^j(J)$, $j\in\Z$, are pairwise disjoint arcs
of great circles, and every neighbourhood of $C$ contains all but
finitely many of them. We move $e$ to $y$ in $m$ small steps along
$J$. In a neighbourhood of each arc $F^j(J)$ with $|j|\le N$ we
repeat all $m$ steps, conjugating them by $F^j$. Near $F^{N+1}(J)$
and $F^{-N-1}(J)$ we repeat only the first $m-1$ steps, and so on.
The numbers of steps on consecutive arcs differ by at most one, and
the additional step moves points only by a small distance
(Figure~\ref{fig:copies}). The resulting homeomorphism $\Psi$ takes
$e$ to $y$ and almost commutes with $F$, so $\Psi F\Psi^{-1}$ is
close to $F$.

We repeat this construction for successive conjugates and for
a sequence of open sets forming a base, keeping the visits obtained
earlier on larger and larger compact sets. The limit is the
required homeomorphism. Let us mention that D.~V.~Anosov and
A.~B.~Katok \cite[Section~3, (3.7)]{AK} also use conjugation to
extend a local map to the successive images of its domain, and that
approximation by conjugation was used in the study of minimality by
Fathi and Herman \cite[Proposition~4.1, Lemma~4.6 and
Section~5.1]{FH}. In these papers the conjugated maps are elements
of an action of the circle on the manifold. Here we conjugate one
fixed homeomorphism $F$, and no action of the circle on the whole
space is needed.

For prescribed sets of fixed points we replace the time-one map of
a flow by a map with a variable time step, which vanishes exactly on
the prescribed set. For the projective spaces we need flows
commuting with the antipodal map. In odd dimensions we use a linear
flow followed by the normalization. In even dimensions we glue the
trajectories of two linear systems along a common section.

\subsection{Organization of the paper}
The paper is organized as follows. In Section~\ref{sec:prelim} we
fix the notation and recall the definitions and the known results
which are used in the paper. Section~\ref{sec:approx} contains the
main tool, approximation by conjugation
(Proposition~\ref{pr:circle}). In Section~\ref{sec:basic} we
construct a flow on $S^d$ and answer the two questions of
\eqref{eq:ulam} (Theorem~\ref{th:Franks}).
Sections~\ref{sec:approx} and~\ref{sec:basic} suffice for this
purpose. In Section~\ref{sec:time} we describe the choice of the
time step of a flow. It is applied in Section~\ref{sec:sphere} to
compact subsets of a sphere of codimension two
(Theorem~\ref{th:marked}) and in Section~\ref{sec:proj} to symmetric
sets, which correspond to subsets of the projective space
(Theorem~\ref{th:sym}). Finally, in Section~\ref{sec:finite} we
prove Theorem~A in a more general form, for closed countable sets
(Theorem~\ref{th:closed}), justify Table~\ref{tab:finite}
(Theorem~\ref{th:table}) and prove Theorem~B.

\section{Preliminaries}\label{sec:prelim}

In this section we fix the notation and collect the definitions and
the facts which will be used throughout the paper. The results taken
from the literature are stated without proofs.

\subsection{Notation}
We denote by $\norm{x}$ the Euclidean norm, by $S^k$ the unit sphere
in $\R^{k+1}$ and by $\nrm(x)=x/\norm x$ the normalization of
a nonzero vector. On the sphere we use the distance
$\dist(x,y)=\norm{x-y}$. For a nonempty compact set $C$ we put
$\dist(x,C)=\min_{y\in C}\norm{x-y}$, and $\diam D$ denotes the
diameter of a set $D$. The closure of $D$ is denoted by
$\overline D$ and the cardinality of a set $A$ by $\#A$.

Throughout this paper, by a \emph{sphere $S^k\subseteq S^d$} we mean
an intersection $S^d\cap L$, where $L$ is a linear subspace of
$\R^{d+1}$ of dimension $k+1$. For $k=1$ this is a \emph{great
circle}. We write $\proj\colon S^d\to\RP^d$ for the natural
projection which identifies $x$ with $-x$. The map $x\mapsto-x$ of
$S^d$ is called the \emph{antipodal map}. The complement of
a projective hyperplane in $\RP^d$ is called a \emph{projective
chart}. It is identified with $\R^d$ by affine coordinates, so we
may speak about affine subspaces of a chart. For $a\in S^d$ we
denote by $\pi_a\colon S^d\setminus\{a\}\to\R^d$ the stereographic
projection from $a$.

An \emph{arc} is a homeomorphic image of the interval $[0,1]$. The
images of $0$ and $1$ are its endpoints. A \emph{division} of an arc
into subarcs is given by finitely many points of the arc. We
consider only the subarcs between consecutive points.

\subsection{Minimal homeomorphisms}
Let $f$ be a homeomorphism of a nonempty topological space $X$.

\begin{definition}\label{def:minimal}
A set $D\subseteq X$ is \emph{invariant} if $f(D)=D$. The
homeomorphism $f$ is \emph{minimal} if $X$ is the only nonempty
closed invariant set.
\end{definition}

The following lemma shows that this definition agrees with the one
given in the Introduction.

\begin{lemma}\label{le:minimal}
A homeomorphism $f$ of $X$ is minimal if and only if
$\overline{\orb_f(x)}=X$ for every $x\in X$.
\end{lemma}

\begin{proof}
The closure of an orbit is a nonempty closed invariant set, and
every closed invariant set contains the closures of the orbits of
its points.
\end{proof}

\begin{example}\label{ex:translation}
The translation $n\mapsto n+1$ of the discrete space $\Z$ is
minimal, although no forward orbit is dense.
\end{example}

The next proposition explains why forward orbits are not considered
in Problem~\eqref{eq:ulam}. It applies to all the spaces
$M\setminus A$ of Theorem~A.

\begin{proposition}[cf.\ {\cite[Theorem~B]{Gott}}]\label{pr:forward}
Let $X$ be a noncompact locally compact Hausdorff space. There is
no homeomorphism $f$ of $X$ such that $\orb_f^+(x)$ is dense in $X$
for every $x\in X$.
\end{proposition}

\begin{proof}
Suppose that such an $f$ exists. Choose a nonempty open set $V$ with
compact closure. For every $x\in\overline V$ the forward orbit of
$f(x)$ meets $V$. Thus the open sets $f^{-j}(V)$, $j\ge1$, cover
$\overline V$. By compactness there is $N$ such that every point of
$\overline V$ returns to $V$ after at most $N$ steps. Applying this
at each return, we see that the forward orbit of any point of $V$ is
contained in the compact set $\bigcup_{j=0}^Nf^j(\overline V)$. This
set is closed and different from $X$, a contradiction.
\end{proof}

The basic example of a minimal homeomorphism is an irrational
rotation of the circle. We say that a homeomorphism $F$ of $S^d$ is
an \emph{irrational rotation on a great circle $C$} if $F(C)=C$ and,
after an isometric identification of $C$ with the unit circle of
$\C$, we have $F(\xi)=\ee^{2\pi\ii\alpha}\xi$ for $\xi\in C$, where
$\alpha$ is irrational.

\begin{theorem}[{\cite[Section~1.2]{BS}}]\label{th:rotation}
If $\alpha$ is irrational, then every forward orbit of the rotation
$\xi\mapsto\ee^{2\pi\ii\alpha}\xi$ of the unit circle is dense. In
particular, this rotation is minimal.
\end{theorem}

We shall use this theorem in the following form.

\begin{lemma}\label{le:circle}
Let $F$ be a homeomorphism of $S^d$ which is an irrational rotation
on a great circle $C$. If $\overline{\orb_F(x)}\cap C\ne\varnothing$
for a point $x\in S^d$, then $C\subseteq\overline{\orb_F(x)}$.
\end{lemma}

\begin{proof}
The set $\overline{\orb_F(x)}\cap C$ is a nonempty closed invariant
subset of $C$. By Theorem~\ref{th:rotation} it is equal to $C$.
\end{proof}

\subsection{Known results on the existence of minimal homeomorphisms}
The non-existence result in dimension two which we need is the
following theorem. We state it in the form given by Franks.

\begin{theorem}[Le Calvez and Yoccoz {\cite{LCY}}, see
{\cite[Theorem~3.2]{Franks}}]\label{th:LCY}
If $A\subseteq S^2$ is a nonempty finite set, then there is no
minimal homeomorphism of $S^2\setminus A$.
\end{theorem}

By \eqref{eq:stereo} the same holds for the plane with a finite,
possibly empty, set of points removed. On the other hand, on many
compact manifolds minimal diffeomorphisms exist.

\begin{theorem}[Fathi and Herman {\cite[Th\'eor\`eme~1]{FH}}]
\label{th:FH}
Every compact connected smooth manifold without boundary which
admits a locally free effective smooth action of the circle admits
a minimal diffeomorphism of class $C^\infty$ isotopic to the
identity.
\end{theorem}

\begin{example}[{\cite[Exemple~3.9(c)]{FH}}]\label{ex:FH}
Let $d=2m+1$. The circle acts freely on the unit sphere $S^d$ of
$\C^{m+1}$ by $z\mapsto\ee^{2\pi\ii t}z$. On $\RP^d$ the induced
action has the kernel $\{1,-1\}$, and dividing by it we obtain
a free action of the circle. By Theorem~\ref{th:FH} the manifolds
$S^d$ and $\RP^d$ admit minimal diffeomorphisms for every odd $d$.
\end{example}

\subsection{Degree and lifting}
For the compact manifolds of even dimension and for the projective
plane we shall need two classical facts from algebraic topology.
The degree of a continuous map $g\colon S^d\to S^d$ is denoted by
$\deg(g)$.

\begin{theorem}[{\cite[pp.~134--135]{Hatcher}}]\label{th:degree}
Let $g,h\colon S^d\to S^d$ be continuous maps, $d\ge1$.
\begin{enumerate}
\item[\rm (a)] If $g$ and $h$ are homotopic, then $\deg(g)=\deg(h)$.
\item[\rm (b)] $\deg(g\circ h)=\deg(g)\deg(h)$ and $\deg(\id)=1$.
\item[\rm (c)] The antipodal map has degree $(-1)^{d+1}$. If $g$ has
no fixed points, then $g$ is homotopic to the antipodal map, hence
$\deg(g)=(-1)^{d+1}$.
\end{enumerate}
\end{theorem}

\begin{theorem}[{\cite[Propositions~1.33 and~1.34]{Hatcher}}]
\label{th:lift}
Let $d\ge2$ and let $\varphi\colon S^d\to\RP^d$ be a continuous map.
\begin{enumerate}
\item[\rm (a)] There is a continuous map $G\colon S^d\to S^d$ such
that $\proj\circ G=\varphi$.
\item[\rm (b)] If two such maps agree at one point, then they are
equal.
\end{enumerate}
\end{theorem}

Here we use the fact that $\proj$ is a covering and that $S^d$ is
simply connected for $d\ge2$. A map $G$ as in (a) is called
a \emph{lift} of $\varphi$. For homeomorphisms we obtain the
following.

\begin{lemma}\label{le:lifthomeo}
Let $d\ge2$ and let $f$ be a homeomorphism of $\RP^d$. There is
a homeomorphism $G$ of $S^d$ such that $\proj\circ G=f\circ\proj$
and $G(-x)=-G(x)$ for every $x\in S^d$.
\end{lemma}

\begin{proof}
Let $G$ be a lift of $f\circ\proj$. Fix $x_0\in S^d$ and let $H$ be
the lift of $f^{-1}\circ\proj$ with $H(G(x_0))=x_0$. It exists,
since the composition of a lift with the antipodal map is again
a lift. Both $H\circ G$ and $G\circ H$ are lifts of $\proj$. The
first one fixes $x_0$ and the second one fixes $G(x_0)$. By
Theorem~\ref{th:lift}(b) both are equal to the identity. Thus $G$
is a homeomorphism. Since $\proj(G(-x))=\proj(G(x))$ and $G$ is
injective, we get $G(-x)=-G(x)$.
\end{proof}

\subsection{Isotopies and the space of homeomorphisms}
Let $M$ be a manifold. Recall the definition of an isotopy given in
the Introduction.

\begin{definition}\label{def:isotopy}
An \emph{isotopy} of $M$ is a continuous map
$H\colon M\times[0,1]\to M$ such that for every $t\in[0,1]$ the map $f_t\colon M\to M$ given by
$f_t(x)=H(x,t)$ is a homeomorphism. It is an isotopy \emph{from
$f_0$ to $f_1$}, where $f_0(x)=H(x,0)$ and $f_1(x)=H(x,1)$, and the
homeomorphisms $f_0$ and $f_1$ are called \emph{isotopic}. The
isotopy is \emph{relative to a set $A$} if $H(x,t)=f_0(x)$ for all
$x\in A$ and $t\in[0,1]$, and it is \emph{supported in a set $K$}
if $H(x,t)=x$ for all $x\notin K$ and $t\in[0,1]$.
\end{definition}

We denote an isotopy by $(f_t)_{t\in[0,1]}$, or briefly by $(f_t)$.
Notice that for compact $M$ the point $f_t^{-1}(x)$ also depends
continuously on $(x,t)$, since $(x,t)\mapsto(f_t(x),t)$ is
a continuous bijection of the compact space $M\times[0,1]$, hence
a homeomorphism.

If $f_0=\id$, an isotopy relative to $A$ fixes every point of $A$
at all times. Two isotopies such that the first one ends where the
second one begins can be concatenated. If $(f_t)$ is an isotopy from
the identity relative to $A$ and $k$ is a homeomorphism of $M$, then
$(kf_tk^{-1})$ is an isotopy from the identity relative to $k(A)$.

The following lemma allows us to move points to prescribed
positions.

\begin{lemma}\label{le:push}
Let $V$ be a connected open subset of a manifold $M$ without
boundary and let $e,y\in V$. There is an isotopy $(h_t)$ of $M$ with
$h_0=\id$, supported in a compact subset of $V$, such that
$h_1(e)=y$. If the dimension of $M$ is at least two, the same holds
for two lists $e_1,\ldots,e_n$ and $y_1,\ldots,y_n$ of the same
length, each consisting of distinct points of $V$, that is, one can
require $h_1(e_i)=y_i$ for all $i$.
\end{lemma}

\begin{proof}
In a closed coordinate ball contained in $V$ we can move its centre
along a segment to any interior point. At each time we fix the
boundary and extend the map linearly along the radii. The segments
from the new centre to the boundary fill the ball and meet only at
that centre, so each map is a homeomorphism. We extend it by the
identity. The points which can be reached from one another by
finitely many such motions and their inverses form open equivalence
classes. Since $V$ is connected, there is only one class.

For lists we move one point at a time, first to auxiliary positions
outside both lists, then to the targets. Each time we avoid the
current positions of the other points. This is possible, because
removing finitely many points from $V$ leaves it connected.
\end{proof}

Let $(M,\rho)$ be a compact metric space and let $\HH(M)$ be the
group of all homeomorphisms of $M$. We put
\[
 D(f,g)=\max\{d_0(f,g),d_0(f^{-1},g^{-1})\},\qquad
 d_0(f,g)=\max_{x\in M}\rho(f(x),g(x)).
\]
For $M=\varnothing$ we put $d_0(f,g)=0$.

\begin{lemma}\label{le:metric}
Let $(M,\rho)$ be a compact metric space.
\begin{enumerate}
\item[\rm (a)] $D$ is a complete metric on $\HH(M)$.
\item[\rm (b)] The maps $(f,g)\mapsto f\circ g$ and
$f\mapsto f^{-1}$ are continuous with respect to $D$. In particular,
for a fixed $h\in\HH(M)$ the conjugation $f\mapsto hfh^{-1}$ is
continuous.
\item[\rm (c)] A family $(f_t)_{t\in[0,1]}$ of homeomorphisms is an
isotopy if and only if the map $t\mapsto f_t$ is continuous with
respect to $D$.
\item[\rm (d)] For every $j\in\Z$ the map $(f,x)\mapsto f^j(x)$ is
continuous on $\HH(M)\times M$.
\end{enumerate}
\end{lemma}

\begin{proof}
(a) Let $(f_n)$ be a Cauchy sequence. Then $f_n\to f$ and
$f_n^{-1}\to h$ uniformly for some continuous maps $f$ and $h$.
Since $f_n(f_n^{-1}(x))\to f(h(x))$, we get $f\circ h=\id$, and
similarly $h\circ f=\id$.

(b) The inversion preserves $D$. For the composition we use
\[
 d_0(fg,f'g')\le d_0(fg,fg')+d_0(fg',f'g')
 \le\omega_f(d_0(g,g'))+d_0(f,f'),
\]
where $\omega_f$ is the modulus of continuity of $f$, and the same
estimate for the inverses.

(c) Let $(f_t)$ be an isotopy. As we noticed after
Definition~\ref{def:isotopy}, both $f_t(x)$ and $f_t^{-1}(x)$ depend
continuously on $(x,t)$. A continuous map on the compact space
$M\times[0,1]$ is uniformly continuous. Hence $d_0(f_t,f_s)\to0$
and $d_0(f_t^{-1},f_s^{-1})\to0$ as $s\to t$. The converse follows
from the inequality
$\rho(f_s(y),f_t(x))\le d_0(f_s,f_t)+\rho(f_t(y),f_t(x))$.

(d) This follows from (b) and from the continuity of the evaluation
$(f,x)\mapsto f(x)$.
\end{proof}

Let us emphasize that the metric $D$ controls also the inverses.
This is needed in (d) for negative $j$. The next lemma will be used
to keep the visits of orbits in an open set after a small
perturbation.

\begin{lemma}\label{le:open}
Let $(M,\rho)$ be a compact metric space, let $K\subseteq M$ be
compact and $U\subseteq M$ open. The set of all $f\in\HH(M)$ such
that
\begin{equation}\label{eq:cover}
                  K\subseteq\bigcup_{j\in\Z} f^{-j}(U)
\end{equation}
is open in $\HH(M)$ with respect to $D$.
\end{lemma}

\begin{proof}
Let $f$ satisfy \eqref{eq:cover} and let $x\in K$. Then
$f^j(x)\in U$ for some $j\in\Z$. By Lemma~\ref{le:metric}(d) the
same $j$ works for all points of a neighbourhood of $x$ and all
maps of a neighbourhood of $f$. We cover $K$ by finitely many such
neighbourhoods and take the intersection of the corresponding
neighbourhoods of $f$.
\end{proof}

\subsection{Arcs on the sphere}
Let $x,e\in S^d$ and $x\ne\pm e$. The \emph{shorter great circle
arc} from $x$ to $e$ is the arc of length less than $\pi$ of the
great circle through $x$ and $e$. Recall that $\nrm$ denotes the
normalization.

Part (b) of the following lemma says that if both endpoints of
a shorter great circle arc are close to a great circle $C$, then
the whole arc is close to $C$. This is true only if the endpoints
are not almost antipodal. Indeed, the great circles through $e$ and
$-e$ fill the whole sphere, so for $x$ close to $-e$ the arc from
$x$ to $e$ may pass far from $C$. The assumption
$\norm{x+e}\ge\gamma$ excludes such points.

\begin{lemma}\label{le:great}
\begin{enumerate}
\item[\rm (a)] Let $x,e\in S^d$, $x\ne\pm e$. The shorter great
circle arc from $x$ to $e$ consists of the point $e$ and of the
points
\begin{equation}\label{eq:great}
          \nrm(x+re)=\frac{x+r e}{\norm{x+r e}},\qquad 0\le r<\infty.
\end{equation}
It is the image of the segment with the endpoints $x$ and $e$ under
the normalization.
\item[\rm (b)] Let $C\subseteq S^d$ be a great circle and
$\gamma>0$. For every $\eps>0$ there is $\delta>0$ with the
following property. If $e\in C$ and $x\in S^d$, $x\ne e$, satisfy
$\dist(x,C)<\delta$ and $\norm{x+e}\ge\gamma$, then all points of
the shorter great circle arc from $x$ to $e$ are at distance less
than $\eps$ from $C$.
\end{enumerate}
\end{lemma}

\begin{proof}
(a) The points $(1-\lambda)x+\lambda e$, $0\le\lambda\le1$, are
positive multiples of $x+re$ with $r=\lambda/(1-\lambda)$, or of $e$
for $\lambda=1$.

(b) Notice that $x\ne-e$, because $\gamma>0$. Let $\delta<\gamma/2$
and let $x'\in C$ be a point with
$\norm{x-x'}<\delta$. For $0\le\lambda\le1$ put
$a=(1-\lambda)x+\lambda e$ and $a'=(1-\lambda)x'+\lambda e$. The
point of the segment from $x'$ to $e$ which is closest to the origin
is its midpoint. Hence
$\norm{a'}\ge\frac12\norm{x'+e}\ge\frac12(\gamma-\delta)\ge\gamma/4$.
Since $\norm{a-a'}<\delta$, we get
\[
 \norm{\nrm(a)-\nrm(a')}\le\frac{2\norm{a-a'}}{\norm{a'}}
              <\frac{8\delta}{\gamma} .
\]
The point $\nrm(a')$ belongs to $C$. It suffices to take
$\delta<\eps\gamma/8$.
\end{proof}

The second lemma will be used to divide an arc into pieces which
have small images under several maps.

\begin{lemma}\label{le:divide}
Let $J$ be an arc and let $g_1,\ldots,g_n\colon J\to S^d$, $n\ge1$,
be continuous injective maps such that every arc $g_i(J)$ has length
at most $\ell<\infty$. For every $\delta>0$ the arc $J$ can be
divided into at most $nq$ subarcs $I$, where $q$ is the least
integer greater than $\ell/\delta$, such that $\diam g_i(I)<\delta$
for $i=1,\ldots,n$.
\end{lemma}

\begin{proof}
Divide each arc $g_i(J)$ into $q$ subarcs of equal length. Their
lengths, hence also their diameters, are less than $\delta$. The
inverse images of the division points give at most $n(q-1)$ points
of $J$. They divide $J$ into at most $n(q-1)+1$ subarcs, and the
image of each of them under $g_i$ is contained in one of the
subarcs of $g_i(J)$.
\end{proof}

\subsection{Flows}
\begin{definition}\label{def:flow}
A \emph{flow} on $S^d$ is a family $(\Phi_t)_{t\in\R}$ of maps
$\Phi_t\colon S^d\to S^d$ with the following properties.
\begin{enumerate}
\item[\rm (i)] $\Phi_0(x)=x$ for every $x\in S^d$.
\item[\rm (ii)] $\Phi_{t+u}(x)=\Phi_t(\Phi_u(x))$ for all
$t,u\in\R$ and $x\in S^d$.
\item[\rm (iii)] The map $(t,x)\mapsto\Phi_t(x)$ is continuous on
$\R\times S^d$.
\end{enumerate}
\end{definition}

By (i) and (ii) we have $\Phi_t(\Phi_{-t}(x))=x$ for every $x$. Thus
every $\Phi_t$ is a homeomorphism and $\Phi_t^{-1}=\Phi_{-t}$. For
a point $x\in S^d$ we use the following terms.
\begin{itemize}
\item The \emph{trajectory} of $x$ is the set
$\{\Phi_t(x)\colon t\in\R\}$. The sets $\{\Phi_t(x)\colon t\ge0\}$
and $\{\Phi_t(x)\colon t\le0\}$ are the \emph{positive} and the
\emph{negative semitrajectory} of $x$.
\item The point $x$ is \emph{stationary} if $\Phi_t(x)=x$ for every
$t\in\R$. The trajectory of $x$ is \emph{periodic} with a period
$p>0$ if $\Phi_p(x)=x$, and \emph{nonperiodic} if the map
$t\mapsto\Phi_t(x)$ is injective.
\end{itemize}
We use the word trajectory for flows and the word orbit for the
iterates of a homeomorphism.

\section{Approximation by conjugation}\label{sec:approx}

In this section we do not construct any particular homeomorphism.
We describe a general method. It starts from a homeomorphism $F$ of
the sphere and a closed invariant set $Z$ such that the orbits of
all points outside $Z$ accumulate on a great circle $C$. It gives
a homeomorphism $G$ which agrees with $F$ on $Z$ and whose orbits
outside $Z$ are dense. The properties of $F$ which we need are
listed in (A1)--(A3) below. Homeomorphisms
with these properties will be constructed in
Sections~\ref{sec:basic}--\ref{sec:proj}. The main result of this
section is Proposition~\ref{pr:circle}.

Let us recall the idea. For a homeomorphism $h$ the orbits of the
conjugate $hFh^{-1}$ are the images under $h$ of the orbits of $F$.
Thus, if $h$ takes a point of $C$ into an open set $U$, then all
orbits of $hFh^{-1}$ outside $h(Z)$ visit $U$. In
Lemma~\ref{le:conj} we show that
$h$ can be chosen in such a way that $hFh^{-1}$ is arbitrarily close
to $F$, although $h$ itself is not close to the identity. In
Lemma~\ref{le:visit} we apply this to a conjugate of $F$ instead of
$F$. In the proof of Proposition~\ref{pr:circle} we repeat this step
for a countable base of open sets and we obtain $G$ as the limit of
the successive conjugates.

We use the metric $D$ of Lemma~\ref{le:metric} on the group of
homeomorphisms of $S^d$. Throughout this section we assume that
$d\ge2$ and that the following objects are given.
\begin{enumerate}
\item[\rm (A1)] $Z\subseteq S^d$ is a closed set, possibly empty,
$X=S^d\setminus Z$, and $F$ is a homeomorphism of $S^d$ such that
$F(Z)=Z$.
\item[\rm (A2)] $C\subseteq X$ is a great circle and $F$ is an
irrational rotation on $C$.
\item[\rm (A3)] $\overline{\orb_F(x)}\cap C\ne\varnothing$ for every
$x\in X$.
\end{enumerate}
We also consider the \emph{symmetric case}, in which in addition
$-Z=Z$ and $F(-x)=-F(x)$ for every $x\in S^d$. By (A3) and
Lemma~\ref{le:circle} we have
\begin{equation}\label{eq:contains}
       C\subseteq\overline{\orb_F(x)}\qquad\text{for every }x\in X .
\end{equation}

We denote by $\HH_Z$ the set of all homeomorphisms $h$ of $S^d$
which fix every point of $Z$. In the symmetric case we require in
addition that $h$ commutes with the antipodal map. For $h\in\HH_Z$
the conjugate $hFh^{-1}$ agrees with $F$ on $Z$, and $h(X)=X$.

The following definition describes the arcs along which a point of
$C$ will be moved.

\begin{definition}\label{def:adm}
An arc $J\subseteq X$ with the endpoints $e\in C$ and $y$ is called
\emph{admissible} if the following conditions are satisfied.
\begin{enumerate}
\item[\rm (J1)] The arcs $F^j(J)$, $j\in\Z$, are pairwise disjoint.
In the symmetric case all the arcs $F^j(J)$ and $-F^j(J)$,
$j\in\Z$, are pairwise disjoint.
\item[\rm (J2)] $\displaystyle\lim_{|j|\to\infty}
        \max_{x\in J}\dist(F^j(x),C)=0$.
\item[\rm (J3)] For every $\eta>0$ there is $k$ such that for
arbitrarily large $N$ the arc $J$ can be divided into at most $k$
subarcs $I$ with $\diam F^{N}(I)<\eta$ and $\diam F^{-N}(I)<\eta$.
\end{enumerate}
\end{definition}

\begin{remark}\label{rem:adm}
Condition (J2) means that every neighbourhood of $C$ contains
$F^j(J)$ for all sufficiently large $|j|$. Notice that the arcs
$F^j(J)$ need not shrink to points. Condition (J3) holds, for
example, if the lengths of the arcs $F^j(J)$ are bounded by
a constant $\ell$. Indeed, by Lemma~\ref{le:divide} applied to the
two maps $F^N$ and $F^{-N}$ we can take for $k$ twice the least
integer greater than $\ell/\eta$. The division of $J$ may depend on
$N$.
\end{remark}

The first lemma contains the construction described in the
Introduction.

\begin{lemma}\label{le:conj}
Let $J$ be an admissible arc with the endpoints $e\in C$ and $y$,
and let $\eps>0$. There is an isotopy $(\Psi_t)_{t\in[0,1]}$ of
$S^d$ such that $\Psi_0=\id$, $\Psi_t\in\HH_Z$ for every $t$,
\begin{equation}\label{eq:conj}
      \Psi_1(e)=y\qquad\text{and}\qquad
      D(\Psi_tF\Psi_t^{-1},F)<\eps\quad\text{for every }t\in[0,1].
\end{equation}
\end{lemma}

\begin{proof}
\step{Step 1. Dividing the arc.}
Take $k$ as in (J3) for $\eta=\eps/2$. The maps $F^i$ preserve the
distances on $C$. Hence there is a neighbourhood $W$ of $C$ such
that
\begin{equation}\label{eq:almostiso}
  \bigl|\dist(F^i(x),F^i(x'))-\dist(x,x')\bigr|<\eps/2
  \qquad\text{for }x,x'\in W,\ |i|\le k .
\end{equation}
Indeed, for each $i$ the left hand side is a continuous function of
$(x,x')$ which vanishes on the compact set $C\times C$. By (J2)
there is $N_0$ such that $F^j(J)\subseteq W$ for $|j|\ge N_0$. By
(J3) we choose $N\ge N_0$ and a division of $J$ into subarcs
$J_1,\ldots,J_m$, numbered successively from $e$ to $y$, such that
$m\le k$ and $\diam F^{\pm N}(J_i)<\eps/2$ for all $i$. Applying
\eqref{eq:almostiso} to the points of $F^{N}(J_i)$ and of
$F^{-N}(J_i)$ we obtain
\begin{equation}\label{eq:pieces}
     \diam F^j(J_i)<\eps\qquad
           \text{for }1\le i\le m,\quad N\le |j|\le N+m.
\end{equation}

\step{Step 2. Moving one point.}
Put $L=N+m$. By (J1) the arcs $F^j(J)$, $|j|\le L$, together with
the arcs $-F^j(J)$ in the symmetric case, are pairwise disjoint.
They are compact, so they have pairwise disjoint neighbourhoods.
Taking the inverse images under $F^j$ we obtain an open set
$V\subseteq X$ containing $J$ such that the sets $F^j(V)$,
$|j|\le L$, and $-F^j(V)$ in the symmetric case, are pairwise
disjoint. Since the inequalities in \eqref{eq:pieces} are strict,
they hold also for sufficiently small connected open neighbourhoods
$V_i\subseteq V$ of the arcs $J_i$, that is,
\begin{equation}\label{eq:piecesV}
     \diam F^j(V_i)<\eps\qquad
           \text{for }1\le i\le m,\quad N\le |j|\le N+m.
\end{equation}

By Lemma~\ref{le:push} there is an isotopy $(h_{i,t})$ with
$h_{i,0}=\id$, supported in a compact subset of $V_i$, such that
$h_{i,1}$ takes the endpoint of $J_i$ which is closer to $e$ along
$J$ to the other endpoint. We put
\[
     \psi_{0,t}=\id,\qquad \psi_{i,t}=h_{i,t}\circ\psi_{i-1,t}
                        \quad(1\le i\le m).
\]
Then $\psi_{m,1}(e)=y$. Since $h_{i,t}$ is the identity outside
$V_i$ and maps $V_i$ onto itself, for every $x$ and $t$
\begin{equation}\label{eq:onestep}
 \text{the points $\psi_{i-1,t}(x)$ and $\psi_{i,t}(x)$ coincide or
 both belong to $V_i$.}
\end{equation}

\step{Step 3. Defining the conjugating map.}
For $|j|\le L$ put $r_j=\min\{m,L-|j|\}$. Thus $r_j=m$ for
$|j|\le N$, the numbers $r_j$ decrease by one at each step from
$|j|=N$ to $|j|=L$, and $r_{\pm L}=0$. We define
\[
       \Psi_t(F^j(x))=F^j(\psi_{r_j,t}(x))
       \qquad\text{for }x\in V,\ |j|\le L,
\]
that is, on $F^j(V)$ we use the first $r_j$ steps conjugated by
$F^j$ (Figure~\ref{fig:copies}). In the symmetric case we put also
$\Psi_t(-F^j(x))=-\Psi_t(F^j(x))$. Outside these sets we put
$\Psi_t=\id$. The sets $F^j(V)$, $|j|\le L$, together with the sets
$-F^j(V)$ in the symmetric case, are open and pairwise disjoint. On
each of them $\Psi_t$ is the identity outside a compact subset
which does not depend on $t$. The same formulas
with $\psi_{r_j,t}^{-1}$ define the inverse. Hence $(\Psi_t)$ is an
isotopy and $\Psi_0=\id$. Since $F(X)=X$ and $V\subseteq X$, each
$\Psi_t$ fixes all points of $Z$. In the symmetric case it commutes
with the antipodal map. Thus $\Psi_t\in\HH_Z$. Moreover,
$\Psi_1(e)=\psi_{m,1}(e)=y$, because $r_0=m$.

\begin{figure}[ht]
\centering
\begin{tikzpicture}[x=1.02cm,y=.61cm,line cap=round]
\foreach \x/\r/\j in {-5/0/-5,-4/1/-4,-3/2/-3,-2/3/-2,-1/3/-1,0/3/0,1/3/1,2/3/2,3/2/3,4/1/4,5/0/5}{
 \draw[thin,densely dashed,black!55] (\x,0)--(\x,3);
 \draw[very thick] (\x,0)--(\x,\r);
 \foreach \y in {0,1,2,3} \fill (\x,\y) circle [radius=1.1pt];
 \node[below] at (\x,-.15) {$\j$};
 \node[above] at (\x,3.2) {$\psi_{\r}$};
}
\draw[->,semithick] (-4.65,.08)--(-4.3,.9);
\draw[->,semithick] (-3.65,1.08)--(-3.3,1.9);
\draw[->,semithick] (-2.65,2.08)--(-2.3,2.9);
\draw[->,semithick] (2.35,2.92)--(2.7,2.1);
\draw[->,semithick] (3.35,1.92)--(3.7,1.1);
\draw[->,semithick] (4.35,.92)--(4.7,.1);
\node[left] at (-5.45,0) {$e$};
\node[left] at (-5.45,3) {$y$};
\node[left] at (-5.45,-.58) {$j$};
\end{tikzpicture}
\caption{The arcs $F^j(J)$ for $N=2$ and $m=3$, drawn as vertical
segments. The label $\psi_r$ above the $j$-th segment means that on
a neighbourhood of $F^j(J)$ the map $\Psi_1$ is equal to
$F^j\psi_{r,1}F^{-j}$, where $r=r_j$. The thick part joins the point
$F^j(e)$ to its image under $\Psi_1$.}
\label{fig:copies}
\end{figure}
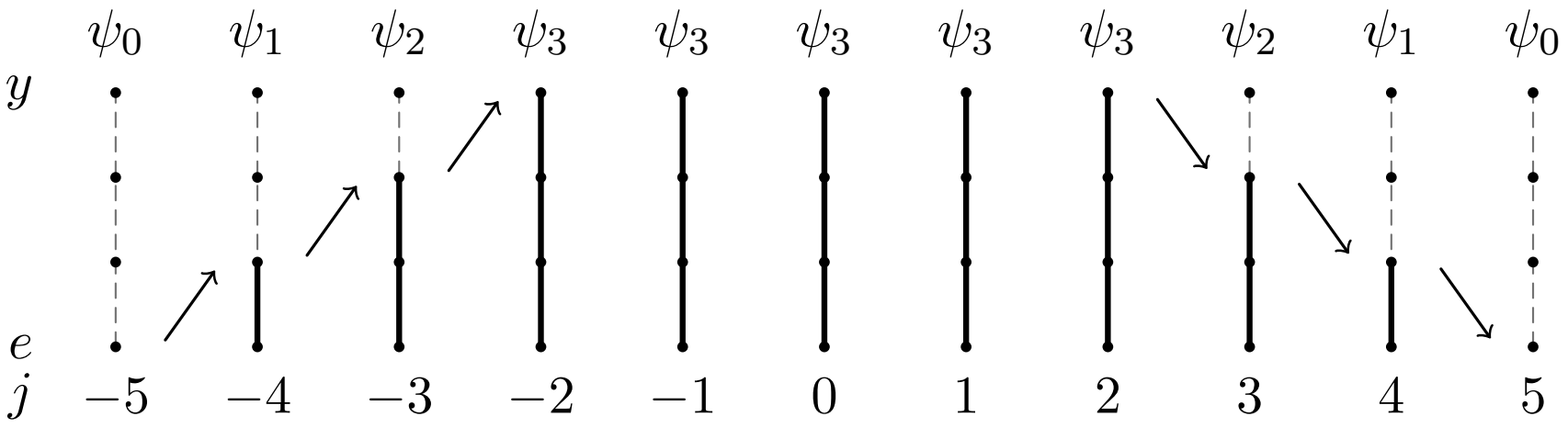

\step{Step 4. Estimating the distance.}
Fix $t$ and write $\Psi=\Psi_t$, $\psi_i=\psi_{i,t}$. Let
$\sigma\in\{1,-1\}$ and $u\in S^d$. We claim that
\begin{equation}\label{eq:commute}
      \dist\bigl(\Psi(F^\sigma(u)),F^\sigma(\Psi(u))\bigr)<\eps .
\end{equation}
If $\Psi$ fixes both $u$ and $F^\sigma(u)$, the two points coincide.
Otherwise one of the points $u$, $F^\sigma(u)$ belongs to a set
$F^i(V)$ with $|i|<L$ or to its antipodal image, because
$r_{\pm L}=0$. By the symmetry it suffices to consider the first
case. Then $u=F^j(x)$ with $x\in V$ and $|j|\le L$,
$|j+\sigma|\le L$, and the two points in \eqref{eq:commute} are
\begin{equation}\label{eq:compare}
         F^{j+\sigma}(\psi_{r_{j+\sigma}}(x))
         \qquad\text{and}\qquad
         F^{j+\sigma}(\psi_{r_j}(x)).
\end{equation}
If $r_{j+\sigma}=r_j$, they coincide. Otherwise the two numbers are
$i-1$ and $i$ for some $1\le i\le m$, and $N\le|j+\sigma|\le N+m$.
By \eqref{eq:onestep} the points $\psi_{i-1}(x)$ and $\psi_i(x)$
coincide or both belong to $V_i$. Hence the points
\eqref{eq:compare} coincide or both belong to
$F^{j+\sigma}(V_i)$, and \eqref{eq:commute} follows from
\eqref{eq:piecesV}.

Substituting $u=\Psi^{-1}(v)$ in \eqref{eq:commute} we see that
$\Psi F\Psi^{-1}$ and its inverse are uniformly within $\eps$ of
$F$ and $F^{-1}$, respectively. This proves \eqref{eq:conj}.
\end{proof}

In the next lemma we pass from $F$ to an arbitrary conjugate of
$F$.

\begin{lemma}\label{le:visit}
Suppose that every nonempty open subset of $S^d$ contains the
endpoint $y$ of an admissible arc. Let $h\in\HH_Z$, let
$U\subseteq S^d$ be a nonempty open set and let $\delta>0$. There
are $h'\in\HH_Z$ and a family $h_t\in\HH_Z$, $0\le t\le1$, with
$h_0=h$ and $h_1=h'$, such that
\begin{enumerate}
\item[\rm (a)] the map $t\mapsto h_tFh_t^{-1}$ is continuous with
respect to $D$ and $D(h_tFh_t^{-1},hFh^{-1})<\delta$ for every $t$,
\item[\rm (b)] every orbit of $h'Fh'^{-1}$ contained in $X$ meets
$U$.
\end{enumerate}
\end{lemma}

\begin{proof}
By Lemma~\ref{le:metric}(b) there is $\eps>0$ such that
$D(g,F)<\eps$ implies $D(hgh^{-1},hFh^{-1})<\delta$. Let $J$ be an
admissible arc from $e\in C$ to a point $y\in h^{-1}(U)$ and let
$(\Psi_t)$ be the isotopy of Lemma~\ref{le:conj} for $J$ and $\eps$.
Put $h_t=h\Psi_t$ and $h'=h_1$. Then (a) follows from
\eqref{eq:conj} and Lemma~\ref{le:metric}(b),(c). For $x\in X$ we
have, by \eqref{eq:contains},
\[
  \overline{\orb_{h'Fh'^{-1}}(h'(x))}
       =h'\bigl(\overline{\orb_F(x)}\bigr)\supseteq h'(C)\ni
       h'(e)=h(y)\in U.
\]
Since $h'(X)=X$ and $U$ is open, this proves (b).
\end{proof}

Now we are ready to prove the main result of this section. Recall
that $X=S^d\setminus Z$, that $F(Z)=Z$ and that $F$ is an irrational
rotation on the great circle $C\subseteq X$.

The proof is a category argument. For a compact set $K\subseteq X$
and an open set $U$ the condition \eqref{eq:cover} is open
(Lemma~\ref{le:open}), and by Lemma~\ref{le:visit} every conjugate
of $F$ can be changed by an arbitrarily small amount so that it is
satisfied. We do not apply the Baire theorem itself, because we want
to obtain also an isotopy from $F$ to the limit map.

\begin{proposition}\label{pr:circle}
Assume \textup{(A1)--(A3)} and suppose that every nonempty open
subset of $S^d$ contains the endpoint $y$ of an admissible arc.
Then there are a homeomorphism $G$ of $S^d$ and an isotopy
$(F_t)_{t\in[0,1]}$ from $F$ to $G$ such that
\begin{enumerate}
\item[\rm (a)] $F_t|_Z=F|_Z$ for every $t$, in particular
$G|_Z=F|_Z$,
\item[\rm (b)] $\overline{\orb_G(x)}=S^d$ for every $x\in X$.
\end{enumerate}
In the symmetric case $G$ and all the maps $F_t$ commute with the
antipodal map.
\end{proposition}

\begin{proof}
Let $K_n=\{x\in S^d\colon\dist(x,Z)\ge1/n\}$ for $n\ge1$ if
$Z\ne\varnothing$, and $K_n=S^d$ otherwise. These are compact sets
whose union is $X$. Let $U_1,U_2,\ldots$ be a countable base of
nonempty open subsets of $S^d$. Enumerate all the pairs $(K_n,U_l)$
in a sequence $(K^{(i)},U^{(i)})$, $i\ge1$.

We construct by induction maps $g_i\in\HH_Z$ and closed balls $B_i$
in the metric $D$, where $i\ge0$. Let $g_0=\id$ and let $B_0$ be the
closed ball of radius one about $F$. Suppose that $g_{i-1}$ and
$B_{i-1}$ are defined and that $g_{i-1}Fg_{i-1}^{-1}$ lies in the
interior of $B_{i-1}$. By Lemma~\ref{le:visit} there are
$g_i\in\HH_Z$ and a continuous path of conjugates of $F$ by
elements of $\HH_Z$, contained in the interior of $B_{i-1}$, which
joins $g_{i-1}Fg_{i-1}^{-1}$ to $g_iFg_i^{-1}$, such that every
orbit of $g_iFg_i^{-1}$ in $X$ meets $U^{(i)}$. In particular,
$g_iFg_i^{-1}$ satisfies \eqref{eq:cover} for the pair
$(K^{(i)},U^{(i)})$. By Lemma~\ref{le:open} we can choose a closed
ball $B_i$ about $g_iFg_i^{-1}$, of positive radius less than
$2^{-i}$, contained in the interior of $B_{i-1}$ and such that all
its elements satisfy \eqref{eq:cover} for this pair.

By Lemma~\ref{le:metric}(a) the balls $B_i$ have a common point
$G$. It satisfies \eqref{eq:cover} for all the pairs. Thus the orbit
of every point $x\in X$ meets every set $U_l$, which gives (b).

To define the isotopy we run through the $i$-th path on the
interval $[1-2^{-i+1},1-2^{-i}]$, $i\ge1$, and put $F_1=G$. For
$t\ge1-2^{-i}$ the map $F_t$ belongs to $B_i$, whose diameter is
less than $2^{-i+1}$. Hence $t\mapsto F_t$ is continuous also at
$t=1$, and $(F_t)$ is an isotopy by Lemma~\ref{le:metric}(c). All
the maps $F_t$ with $t<1$ are conjugates of $F$ by elements of
$\HH_Z$, so they agree with $F$ on $Z$ and, in the symmetric case,
commute with the antipodal map. These properties pass to the limit
$G$.
\end{proof}

\section{The two questions of Franks}\label{sec:basic}

In this section we give the first application of
Proposition~\ref{pr:circle} and we answer the two questions of
\eqref{eq:ulam}. We construct a flow $\Phi$ on $S^d$, $d\ge3$, and
we take for $F$ its time-one map $\Phi_1$. The flow rotates a great
circle $C$ and has two stationary points $P_-$ and $P_+$. The
trajectories of the points outside a set $Z$ approach $C$ as
$t\to+\infty$ or as $t\to-\infty$, where $Z=\{P_-,P_+\}$ or $Z$ is
a half of a great circle with the endpoints $P_-$ and $P_+$. This
gives (A1)--(A3). For the admissible arcs we take arcs of great
circles with one endpoint on $C$. Their images under the flow are
again arcs of great circles (Lemma~\ref{le:arcs}).

The main result of this section is Theorem~\ref{th:Franks}. For two
fixed points it follows directly from Proposition~\ref{pr:circle}.
The sphere without two points is homeomorphic to
$\R^d\setminus\{0\}$, so this answers the second question. For one
fixed point, which corresponds to the space $\R^d$, we take
$Z$ equal to the half of a great circle and we collapse it to
a point. The same flow will be used in Section~\ref{sec:sphere}.

\subsection{The coordinates}
We begin with the idea of the coordinates which will be used. Fix
a great circle $C$ in $S^d$. Every point of $S^d$ outside $C$ lies
on exactly one open hemisphere of dimension two whose boundary is
$C$. These hemispheres are parametrized by the points $v$ of the
sphere $S^{d-2}$. For $d=3$ they are like the pages of a book whose
binding is the circle $C$. We identify each hemisphere with the
plane $\C$ by the central projection. Then a point approaches $C$
if and only if its coordinate $w\in\C$ tends to infinity, and the
half-lines of the plane correspond to arcs of great circles which
end on $C$ (Lemma~\ref{le:great}(a)). In this way the trajectories
approaching $C$ and the admissible arcs will be given by simple
formulas.

Now we pass to the details. Let $d\ge3$. We regard $S^d$ as the unit sphere of
$\C\times\R^{d-1}$ and write its points as $(u,z)$, where
$|u|^2+\norm z^2=1$. The points with $z=0$ form a great circle $C$.
We identify the point $(\xi,0)\in C$ with $\xi\in\C$, $|\xi|=1$. For
$v\in S^{d-2}\subseteq\R^{d-1}$ and $w\in\C$ put
\begin{equation}\label{eq:chart}
        \iota_v(w)=\frac{(w,v)}{\sqrt{1+|w|^2}} .
\end{equation}
The map $(w,v)\mapsto\iota_v(w)$ is a homeomorphism of
$\C\times S^{d-2}$ onto $S^d\setminus C$. Its inverse divides both
coordinates of $(u,z)$ by $\norm z$. The set $\iota_v(\C)$ will be
called the \emph{plane over $v$}. It is an open hemisphere of the
two-dimensional sphere $S^d\cap(\C\times\R v)$. A direct computation
gives
\begin{equation}\label{eq:distC}
   \dist(\iota_v(w),C)^2=2-\frac{2|w|}{\sqrt{1+|w|^2}} .
\end{equation}
Thus the distance of $\iota_v(w)$ to $C$ tends to zero if and only
if $|w|\to\infty$. More precisely, $\iota_v(w)\to\xi\in C$ if and
only if $|w|\to\infty$ and $w/|w|\to\xi$, even when $v$ varies.

Let $v_\pm=(\pm1,0)\in S^{d-2}\subseteq\R\times\R^{d-2}$. The points
of $S^{d-2}$ different from $v_-$ and $v_+$ are parametrized by
\[
             v(s,\theta)=\left(\tanh s,\frac{\theta}{\cosh s}\right),
                 \qquad s\in\R,\quad\theta\in S^{d-3},
\]
and $v(s,\theta)\to v_\pm$ as $s\to\pm\infty$. For $d=3$ there are
just two values of $\theta$, namely $1$ and $-1$.

The flow will move the planes over $v(s,\theta)$ from $v_-$ towards
$v_+$ by translating the parameter $s$. Therefore we replace the
coordinate $w$ in the plane by a coordinate $b$ which is constant
along the trajectories.

Fix an irrational number $\alpha$ and put
$R_t=\exp(2\pi\ii\alpha t)$ for $t\in\R$. Fix also a continuous
function $c\colon S^{d-3}\to\R$. It will be chosen in two different
ways in the proof of Theorem~\ref{th:Franks}. For $s\in\R$, $b\in\C$
and $\theta\in S^{d-3}$ we denote by $x(s,b,\theta)$ the point
$\iota_{v(s,\theta)}(w)$ with
\begin{equation}\label{eq:line}
            w=R_s\bigl(b\cosh s-c(\theta)\sinh s\bigr)
              =\tfrac12 R_s\bigl((b-c(\theta))\ee^s
                    +(b+c(\theta))\ee^{-s}\bigr).
\end{equation}
The map $(s,b,\theta)\mapsto x(s,b,\theta)$ is a homeomorphism of
$\R\times\C\times S^{d-3}$ onto the complement of $C$ and of the
planes over $v_-$ and $v_+$. Indeed, $v$ determines $s$ and
$\theta$, and then \eqref{eq:line} determines $b$. We call
$(s,b,\theta)$ the \emph{coordinates} of the point
$x(s,b,\theta)$.

\subsection{The flow}
We put
\begin{equation}\label{eq:flow}
 \begin{aligned}
 \Phi_t(x(s,b,\theta))&=x(s+t,b,\theta),\\
 \Phi_t(\iota_{v_\pm}(w))&=\iota_{v_\pm}(\ee^{\pm t}R_tw),\\
 \Phi_t(\xi)&=R_t\xi\qquad\text{for }\xi\in C .
 \end{aligned}
\end{equation}
Let $P_\pm=\iota_{v_\pm}(0)$. These two points are antipodal.

\begin{lemma}\label{le:flow}
The formulas \eqref{eq:flow} define a flow $\Phi$ on $S^d$. The
circle $C$ and the planes over $v_-$ and $v_+$ are invariant, the
points $P_-$ and $P_+$ are fixed, and $\Phi_1$ is an irrational
rotation on $C$.
\end{lemma}

\begin{proof}
The flow law holds on each of the three invariant sets, and the
continuity is clear on the open set of points with coordinates. Let
a point with coordinates $(s,b,\theta)$ lie in the plane over
$v=v(s,\theta)$ at $w$. By \eqref{eq:line} and the addition formulas
for $\cosh$ and $\sinh$, its image under $\Phi_t$ lies in the plane
over $v(s+t,\theta)$ at
\begin{equation}\label{eq:move}
  w'=\frac{\cosh(s+t)}{\cosh s}\,R_t w
               -c(\theta)\,\frac{\sinh t}{\cosh s}\,R_{s+t}.
\end{equation}
As $s\to\pm\infty$, the ratio $\cosh(s+t)/\cosh s$ tends to
$\ee^{\pm t}$ and the last term tends to zero, uniformly for bounded
$t$. This gives the continuity at the points of the planes over
$v_\pm$. Moreover, the ratio lies between $\ee^{-|t|}$ and
$\ee^{|t|}$ and the last term is bounded for bounded $t$. The same
holds for the second formula in \eqref{eq:flow}. Hence, if
$|w|\to\infty$ and $w/|w|\to\xi$, then $|w'|\to\infty$ and
$\bigl|w'/|w'|-R_t\xi\bigr|\to0$, uniformly for $t$ in a bounded
interval.
This gives the continuity at the points of $C$.
\end{proof}

The next lemma describes the behaviour of the trajectories. Recall
that the function $c$ enters the definition \eqref{eq:line} of the
coordinates.

\begin{lemma}\label{le:traj}
\begin{enumerate}
\item[\rm (a)] If $x=\iota_{v_+}(w)$ with $w\ne0$, then
$\dist(\Phi_t(x),C)\to0$ as $t\to+\infty$. If $x=\iota_{v_-}(w)$
with $w\ne0$, then $\dist(\Phi_t(x),C)\to0$ as $t\to-\infty$.
\item[\rm (b)] Let $x$ have the coordinates $(s,b,\theta)$. The
trajectory of $x$ is nonperiodic and consists of the points
$x(s',b,\theta)$, $s'\in\R$. If $b\ne c(\theta)$, then
$\dist(\Phi_t(x),C)\to0$ as $t\to+\infty$. If $b\ne-c(\theta)$,
then $\dist(\Phi_t(x),C)\to0$ as $t\to-\infty$.
\item[\rm (c)] The point $x(s,b,\theta)$ lies at the origin $w=0$ of
its plane if and only if $b=c(\theta)\tanh s$.
\end{enumerate}
\end{lemma}

\begin{proof}
By \eqref{eq:distC} we have to check when $|w|\to\infty$. In (a)
this follows from \eqref{eq:flow}, and in (b) from the second
expression in \eqref{eq:line}. Assertion (c) follows from the first
expression in \eqref{eq:line}.
\end{proof}

Let us explain the role of the function $c$. For $c=1$ every
trajectory other than the two stationary points approaches $C$ in
at least one direction of time, because $b$ cannot be equal to both
$1$ and $-1$. If $c(\theta_0)=0$, then the trajectory with $b=0$
and $\theta=\theta_0$ stays at the origins of its planes. It joins
$P_-$ to $P_+$ and does not approach $C$ at all. Together with
$P_-$ and $P_+$ it forms a half of a great circle. In the proof of
Theorem~\ref{th:Franks} this half of a great circle will be
collapsed to a point, which gives a homeomorphism with one fixed
point.

Now we describe the arcs which will be used in
Proposition~\ref{pr:circle}.

\begin{lemma}\label{le:arcs}
Let $y=x(s_*,b,\theta)$ be a point with $\Ima b\ne0$, let
$e=R_{s_*}\in C$ and let $J$ be the shorter great circle arc from
$y$ to $e$.
\begin{enumerate}
\item[\rm (a)] The points of $J$ other than $e$ are the points
$x(s_*,b+r,\theta)$, $r\ge0$.
\item[\rm (b)] For every $t\in\R$ the arc $\Phi_t(J)$ is the shorter
great circle arc from $\Phi_t(y)$ to $R_{s_*+t}\in C$. Its points
other than $R_{s_*+t}$ lie in the plane over $v(s_*+t,\theta)$.
\item[\rm (c)] $\displaystyle\lim_{|t|\to\infty}
      \max_{x\in J}\dist(\Phi_t(x),C)=0$.
\end{enumerate}
Moreover, the points $y$ of this form are dense in $S^d$.
\end{lemma}

\begin{proof}
(a) By \eqref{eq:line}, replacing $b$ by $b+r$ adds
$r\cosh s_*\,R_{s_*}$ to $w$. Thus the points $x(s_*,b+r,\theta)$,
$r\ge0$, form a half-line in the plane over $v=v(s_*,\theta)$ which
starts at $y$ and has the direction $R_{s_*}$. On the other hand,
by \eqref{eq:chart}, for $x=\iota_v(w)$ and $\xi\in C$ the point
$\nrm(x+r'\xi)$ is equal to $\iota_v(w+r'\sqrt{1+|w|^2}\,\xi)$. Now
(a) follows from Lemma~\ref{le:great}(a).

(b) By (a) and \eqref{eq:flow} the points of $\Phi_t(J)$ other than
$\Phi_t(e)=R_{s_*+t}$ are the points $x(s_*+t,b+r,\theta)$, $r\ge0$.
We apply (a) with $s_*+t$ in place of $s_*$.

(c) Let $s=s_*+t$. Since $c(\theta)$ and $r$ are real, for the point
$x(s,b+r,\theta)$ formula \eqref{eq:line} gives
\[
           |w|=|(b+r)\cosh s-c(\theta)\sinh s|
                     \ \ge\ |\Ima b|\cosh s .
\]
The bound tends to infinity as $|s|\to\infty$, uniformly in $r$,
and we use \eqref{eq:distC}.

The last assertion is clear, since the points with coordinates form
an open dense set.
\end{proof}

\begin{figure}[ht]
\centering
\begin{tikzpicture}[x=1.04cm,y=1.04cm,>=stealth,line cap=round,
     dot/.style={circle,fill=black,inner sep=1.35pt}]
  \begin{scope}[shift={(-4.05,0)}]
   \draw[semithick] (0,0) circle (1.34);
   \draw[semithick,->] (145:1.34) arc(145:86:1.34);
   \draw[semithick,->] (-145:1.34) arc(-145:-86:1.34);
   \node[dot,label=left:$v_-$] at (-1.34,0) {};
   \node[dot,label=right:$v_+$] at (1.34,0) {};
   \node at (0,.8) {$\theta=1$};
   \node at (0,-.8) {$\theta=-1$};
  \end{scope}
  \begin{scope}[shift={(0,0)}]
   \draw[thin] (0,0) circle (1.34);
   \draw[thin,gray] (0,0)--(45:1.34) (0,0)--(1.34,0);
   \draw[very thick] (1.34,0) arc(0:45:1.34);
   \node[dot,label=right:$1$] at (1.34,0) {};
   \node[dot,label=above right:{$\frac{1+\ii}{\sqrt{2}}$}] at (45:1.34) {};
   \node at (0,-.52) {$s\to-\infty$};
  \end{scope}
  \begin{scope}[shift={(4.15,0)}]
   \draw[thin] (0,0) circle (1.34);
   \draw[thin,gray] (0,0)--(135:1.34) (0,0)--(1.34,0);
   \draw[very thick] (1.34,0) arc(0:135:1.34);
   \node[dot,label=right:$1$] at (1.34,0) {};
   \node[dot,label=above left:{$\frac{-1+\ii}{\sqrt{2}}$}] at (135:1.34) {};
   \node at (0,-.52) {$s\to+\infty$};
  \end{scope}
\end{tikzpicture}
\caption{Left: the two meridians of the circle $S^1$ of the
parameters $v$ for $d=3$. Middle and right: the limits of the arcs
$\Phi_t(J)$ on $C$ for $c=1$ and $b=\ii$, after removing the
rotation. Their lengths are $\pi/4$ and $3\pi/4$.}
\label{fig:arcs}
\end{figure}
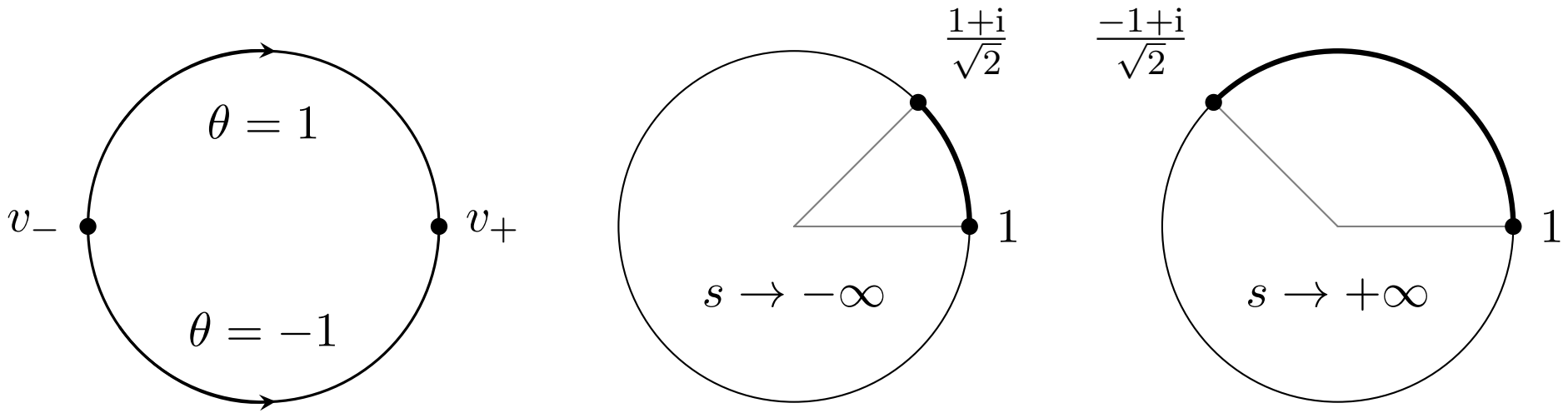

Notice that the arcs $\Phi_t(J)$ need not shrink to points as
$|t|\to\infty$. For instance, for $b=\ii$ and $c=1$ the directions
of the two endpoints, after removing the rotation $R_s$, are $1$ and
$(\ii-\tanh s)/|\ii-\tanh s|$ (Figure~\ref{fig:arcs}).

For one fixed point we shall collapse an invariant semicircle to
a point. The following lemma justifies this operation.

\begin{lemma}\label{le:collapse}
Let $\Gamma\subseteq S^d$ be a closed half of a great circle with
the endpoints $P_-$ and $P_+$.
\begin{enumerate}
\item[\rm (a)] The quotient space $S^d/\Gamma$, obtained by
collapsing $\Gamma$ to a point, is homeomorphic to $S^d$.
\item[\rm (b)] If $(f_t)$ is an isotopy of $S^d$ such that
$f_t(\Gamma)=\Gamma$ for every $t$, then the induced maps of
$S^d/\Gamma$ form an isotopy relative to the point $\Gamma$.
\end{enumerate}
\end{lemma}

\begin{proof}
(a) The stereographic projection from $P_+$ takes
$\Gamma\setminus\{P_+\}$ onto a closed ray starting at the origin,
say in the direction $u\in S^{d-1}$. In polar coordinates we get
\begin{equation}\label{eq:ray}
        S^d\setminus\Gamma\ \cong\
        (0,\infty)\times(S^{d-1}\setminus\{u\})\ \cong\ \R^d.
\end{equation}
The quotient $S^d/\Gamma$ is a compact Hausdorff space which
contains a copy of $S^d\setminus\Gamma$ as the complement of one
point. Hence it is the one-point compactification of $\R^d$, that
is, a sphere.

(b) Each $f_t$ induces a continuous bijection of the quotient, and
the same holds for $f_t^{-1}$. The product of the quotient map with
the identity of $[0,1]$ is a closed map, hence a quotient map. Thus
the induced maps are homeomorphisms which depend continuously on
$(x,t)$.
\end{proof}

\subsection{The answer to the two questions}
Now we are ready to prove the first main result. It contains
Corollary~\ref{co:ulam}.

\begin{theorem}\label{th:Franks}
Let $d\ge3$ and let $A\subseteq S^d$ be a set consisting of one or
two points. There is a homeomorphism $f$ of $S^d$, isotopic to the
identity relative to $A$, such that $\Fix(f)=A$ and
$\overline{\orb_f(x)}=S^d$ for every $x\in S^d\setminus A$. In
particular, $\R^d$ and $\R^d\setminus\{0\}$ admit minimal
homeomorphisms.
\end{theorem}

\begin{proof}
We use the flow $\Phi$ of Lemma~\ref{le:flow} and its time-one map
$F=\Phi_1$. Recall that $F$ is an irrational rotation on $C$ and
that $P_\pm=\iota_{v_\pm}(0)$.

\step{Step 1. Two points.}
Let $c=1$ and $Z=\{P_-,P_+\}$. We check the assumptions of
Proposition~\ref{pr:circle}. Conditions (A1) and (A2) hold by
Lemma~\ref{le:flow}. Let $x\in S^d\setminus Z$, $x\notin C$. Since
$b$ cannot be equal to both $1$ and $-1$, Lemma~\ref{le:traj}(a),(b)
shows that $\dist(F^n(x),C)\to0$ as $n\to+\infty$ or as
$n\to-\infty$. This gives (A3).

Let $U$ be a nonempty open set. By Lemma~\ref{le:arcs} there is
a point $y=x(s_*,b,\theta)\in U$ with $\Ima b\ne0$. Let $J$ be the
arc of this lemma. It does not contain $P_\pm$. By
Lemma~\ref{le:arcs}(b), the arcs $F^j(J)$ without their endpoints
on $C$ lie in the planes over $v(s_*+j,\theta)$, which are different
for different $j$. Their endpoints $R_{s_*+j}$ are different, because
$\alpha$ is irrational. This gives (J1). Condition (J2) follows from
Lemma~\ref{le:arcs}(c). The arcs $F^j(J)$ have lengths less than
$\pi$, so (J3) holds by Remark~\ref{rem:adm}. Thus $J$ is
admissible.

By Proposition~\ref{pr:circle} there are a homeomorphism $G$ and an
isotopy from $F$ to $G$ which fixes $P_-$ and $P_+$. We precede it
by the isotopy $\Phi_t$, $0\le t\le1$, from the identity to $F$.
Thus $G$ is isotopic to the identity relative to $Z$. All orbits of
$G$ outside $Z$ are dense, so $\Fix(G)=Z$.

\step{Step 2. One point.}
Fix $\theta_0\in S^{d-3}$ and let
$c(\theta)=\norm{\theta-\theta_0}$. Then $c$ vanishes only at
$\theta_0$. The trajectory of the point with the coordinates
$(0,0,\theta_0)$ lies at the origins of its planes, by
Lemma~\ref{le:traj}(c). Together with the points $P_-$ and $P_+$ it
forms the set
\[
  \Gamma=\{\iota_{v(s,\theta_0)}(0)\colon s\in\R\}\cup\{P_-,P_+\},
\]
which is a closed half of a great circle. Let $Z=\Gamma$. Then
$\Phi_t(Z)=Z$ for every $t$, and (A1), (A2) hold. If
$x\notin Z\cup C$ has the coordinates $(s,b,\theta)$, then
$b=c(\theta)=-c(\theta)$ is impossible, since it would give $b=0$
and $\theta=\theta_0$. By Lemma~\ref{le:traj} we obtain (A3) as in
Step~1. The arcs $J$ of Lemma~\ref{le:arcs} are disjoint from
$\Gamma$, because $\Ima(b+r)\ne0$. They are admissible by the same
argument as in Step~1.

By Proposition~\ref{pr:circle} there are a homeomorphism $G$ with
all orbits outside $\Gamma$ dense and an isotopy from $F$ to $G$
whose maps agree with $F$ on $\Gamma$. In particular, they map
$\Gamma$ onto itself. Preceding it by $\Phi_t$, $0\le t\le1$, we
obtain an isotopy $(f_t)$ from the identity to $G$ with
$f_t(\Gamma)=\Gamma$. By Lemma~\ref{le:collapse} the quotient
$S^d/\Gamma$ is a sphere, and $G$ induces a homeomorphism of this
sphere which is isotopic to the identity relative to the point
$\Gamma$. The quotient map is a homeomorphism of
$S^d\setminus\Gamma$ onto the complement of this point. Hence the
point $\Gamma$ is the only fixed point and all other orbits are
dense.

\step{Step 3. The position of the points.}
In both cases we have obtained a homeomorphism $G$ of a sphere with
the required properties for some set $A_0$ of one or two points. By
Lemma~\ref{le:push} there is a homeomorphism $k$ of $S^d$ with
$k(A_0)=A$. The homeomorphism $f=kGk^{-1}$ has the required
properties for $A$.

\step{Step 4. The Euclidean spaces.}
Let $A=\{a\}$. The stereographic projection $\pi_a$ is
a homeomorphism of $S^d\setminus\{a\}$ onto $\R^d$, and the
restriction of $f$ to $S^d\setminus\{a\}$ is minimal. If
$A=\{a,a'\}$, then $\pi_a$ takes $S^d\setminus A$ onto $\R^d$ with
one point removed, and the restriction of $f$ is again minimal.
\end{proof}

\section{The time step of a flow}\label{sec:time}

In Section~\ref{sec:basic} the set of fixed points consisted of
stationary points of the flow. Now we want to prescribe a larger set
$Z$ of fixed points. To this end we replace the time-one map of
a flow $\Phi$ by the map
\[
             F(x)=\Phi_{a(x)}(x),
\]
where the time step $a(x)\ge0$ vanishes exactly on $Z$. Thus the
points of $Z$ are fixed, and every other point is moved along its
trajectory.

As in Section~\ref{sec:approx}, we do not construct here any
particular flow. We show that if a flow and a set $Z$ satisfy the
conditions (B1), (B2), (F1) and (F2) stated below, then the map $F$
satisfies the assumptions of Proposition~\ref{pr:circle}. These
conditions concern only the trajectories of the flow. The main
result of this section is Proposition~\ref{pr:flow}. It will be
applied in Sections~\ref{sec:sphere} and~\ref{sec:proj}.

Throughout this section $d\ge2$ and the following objects are
given.
\begin{enumerate}
\item[\rm (B1)] $\Phi$ is a flow on $S^d$ and $C\subseteq S^d$ is
a great circle such that $\Phi_t(\xi)=R_t\xi$ for $\xi\in C$ and
$t\in\R$. Here $R_t=\exp(2\pi\ii\alpha t)$ with $\alpha$ irrational,
and $C$ is identified with the unit circle of $\C$ by an isometry.
\item[\rm (B2)] $Z\subseteq S^d$ is a closed set, possibly empty,
disjoint from $C$.
\end{enumerate}
In the \emph{symmetric case} we assume in addition that $-Z=Z$ and
$\Phi_t(-x)=-\Phi_t(x)$ for all $t$ and $x$. Let us emphasize that
the set $Z$ need not be invariant under the flow.

The time step has to be chosen with some care. If it changed too
quickly along a trajectory, a point could be moved past another
point of the same trajectory, and $F$ would not be injective.
Condition \eqref{eq:lipschitz} of the following lemma excludes
this.

\begin{lemma}\label{le:time}
There is a continuous function $a\colon S^d\to[0,1]$ such that
$a(x)=0$ if and only if $x\in Z$, $a=1$ in a neighbourhood of $C$,
and
\begin{equation}\label{eq:lipschitz}
       |a(\Phi_t(x))-a(x)|\le |t|/2
       \qquad\text{for all }x\in S^d,\ t\in\R .
\end{equation}
For every such function the maps
\[
      F_\lambda(x)=\Phi_{\lambda a(x)}(x),\qquad 0\le\lambda\le1,
\]
form an isotopy from the identity to $F=F_1$ relative to $Z$. In
the symmetric case $a$ can be chosen so that $a(-x)=a(x)$, and then
the maps $F_\lambda$ commute with the antipodal map.
\end{lemma}

\begin{proof}
\step{Step 1. The function $a$.}
Choose a continuous function $q\colon S^d\to[0,1]$ which vanishes
exactly on $Z$ and is equal to one in a neighbourhood $W_0$ of $C$.
If $Z\ne\varnothing$, we can take
$q(x)=\min\{1,2\dist(x,Z)/\delta\}$, where
$\delta=\min_{y\in C}\dist(y,Z)>0$. If $Z=\varnothing$, we take
$q=1$. We put
\begin{equation}\label{eq:step}
     a(x)=\inf_{s\in\R}\bigl(q(\Phi_s(x))+|s|/2\bigr).
\end{equation}
Since $0\le q\le1$, the infimum is attained for some $|s|\le2$.
Hence $a$ is continuous, $0\le a\le q\le 1$, and $a(x)=0$ if and
only if $q(x)=0$. By compactness and invariance of $C$ there is
a neighbourhood $W$ of $C$ such that $\Phi_s(W)\subseteq W_0$ for
$|s|\le2$. Then $a=1$ on $W$. Replacing $s$ by $s-t$ in
\eqref{eq:step} written for the point $\Phi_t(x)$, we get
\[
   a(\Phi_t(x))=\inf_{s\in\R}\bigl(q(\Phi_s(x))+|s-t|/2\bigr)
           \le a(x)+|t|/2 ,
\]
and \eqref{eq:lipschitz} follows by symmetry. In the symmetric case
$q(-x)=q(x)$, hence $a(-x)=a(x)$.

\step{Step 2. The isotopy.}
Fix $\lambda\in[0,1]$ and $x\in S^d$. The map $F_\lambda$ takes the
point $\Phi_t(x)$ to $\Phi_{\vartheta(t)}(x)$, where
$\vartheta(t)=t+\lambda a(\Phi_t(x))$. By \eqref{eq:lipschitz} we
have $\vartheta(t')-\vartheta(t)\ge(t'-t)/2$ for $t<t'$, and
$|\vartheta(t)-t|\le1$. Thus $\vartheta$ is an increasing
homeomorphism of $\R$. If the trajectory of $x$ is periodic and $x$
is not stationary, let $p>0$ be its least period. Then
$\vartheta(t+p)=\vartheta(t)+p$, so $\vartheta$ induces a bijection
of $\R/p\Z$, that is, of the trajectory. A stationary point is
fixed.
Consequently, $F_\lambda$ maps every trajectory bijectively onto
itself, hence it is a continuous bijection of $S^d$. The same holds
for the map $(\lambda,x)\mapsto(\lambda,F_\lambda(x))$ of the
compact space $[0,1]\times S^d$, which is therefore
a homeomorphism. It follows that $(F_\lambda)$ is an isotopy.
Clearly $F_0=\id$ and every $F_\lambda$ fixes all points of $Z$,
since $a=0$ on $Z$. The symmetry is obvious.
\end{proof}

From now on $a$ and $F$ are as in Lemma~\ref{le:time}. Since $F$
moves every point along its trajectory, the iterates of $F$ can be
described by the times
\begin{equation}\label{eq:times}
   F^j(x)=\Phi_{s_j(x)}(x),\qquad s_0(x)=0,\qquad
   s_{j+1}(x)-s_j(x)=a(F^j(x))\quad(j\in\Z).
\end{equation}
The functions $s_j\colon S^d\to\R$ are continuous, and
$s_j(x)\le s_{j+1}(x)$ with strict inequality for $x\notin Z$.

\begin{lemma}\label{le:times}
Let $x\in S^d$.
\begin{enumerate}
\item[\rm (a)] If the positive semitrajectory of $x$ is disjoint
from $Z$, then $s_n(x)\to+\infty$ as $n\to+\infty$. If the negative
semitrajectory of $x$ is disjoint from $Z$, then
$s_{-n}(x)\to-\infty$ as $n\to+\infty$.
\item[\rm (b)] If $x$ has a semitrajectory disjoint from $Z$ along
which $\dist(\Phi_t(x),C)\to0$, then
$\overline{\orb_F(x)}\cap C\ne\varnothing$.
\end{enumerate}
\end{lemma}

\begin{proof}
(a) The sequence $s_n(x)$, $n\ge0$, is nondecreasing. Suppose that
it has a finite limit $s\ge0$. Then $F^n(x)\to\Phi_s(x)$ and
$a(F^n(x))=s_{n+1}(x)-s_n(x)\to0$. Hence $a(\Phi_s(x))=0$, that is,
$\Phi_s(x)\in Z$, a contradiction. The second case is analogous.

(b) By (a) the times $s_n(x)$ or $s_{-n}(x)$ tend to infinity along
this semitrajectory. Hence the distance of $F^n(x)$ or of
$F^{-n}(x)$ to $C$ tends to zero. By compactness a subsequence
converges to a point of $C$.
\end{proof}

Now we formulate conditions on arcs in terms of the flow.

\begin{definition}\label{def:flowadm}
An arc $J\subseteq S^d$ with the endpoints $e\in C$ and $y$ is
\emph{adapted to the flow} if the following conditions are
satisfied.
\begin{enumerate}
\item[\rm (K1)] The points of $J$ other than $e$ lie on pairwise
distinct nonperiodic trajectories which are disjoint from $Z$. In
the symmetric case we require that $J\cap(-J)=\varnothing$ and that
the same holds for the points of $J\cup(-J)$ other than $e$ and
$-e$.
\item[\rm (K2)] $\displaystyle\lim_{|t|\to\infty}
        \max_{x\in J}\dist(\Phi_t(x),C)=0$.
\item[\rm (K3)] The lengths of the arcs $\Phi_t(J)$, $t\in\R$, are
bounded by a constant.
\end{enumerate}
\end{definition}

Notice that in the symmetric case the endpoints $e$ and $-e$ are
not considered in (K1). They lie on the same trajectory, namely on
the circle $C$.

Recall that admissible arcs were defined in
Definition~\ref{def:adm} by the conditions (J1)--(J3) on the
iterates of a homeomorphism.

\begin{lemma}\label{le:flowarc}
Every arc adapted to the flow is admissible for the homeomorphism
$F$ and the set $Z$.
\end{lemma}

\begin{proof}
Let $J$ be an arc adapted to the flow, with the endpoints $e\in C$
and $y$. The circle $C$ is a periodic trajectory, so by (K1) the
trajectories of the points of $J$ are disjoint from $Z$, and those
of the points other than $e$ are disjoint from $C$. In particular
$J\subseteq S^d\setminus Z$.

\step{Condition \textup{(J1)}.}
Let $x,x'\in J\setminus\{e\}$ and $F^j(x)=F^i(x')$. By
\eqref{eq:times} the points $x$ and $x'$ lie on the same trajectory,
so $x=x'$ by (K1). Since this trajectory is nonperiodic, we get
$s_j(x)=s_i(x)$, hence $i=j$. On $C$ we have $F^j(e)=R_je$, because
$a=1$ on $C$. These points are different for different $j$. In the
symmetric case the same argument applies to the points of $J\cup(-J)$
other than $\pm e$, and $R_je\ne-R_ie$ for all $i,j$, because no
integer multiple of an irrational part of the full turn is a half
turn.

\step{Condition \textup{(J2)}.}
By Lemma~\ref{le:times}(a) we have $s_n(x)\to+\infty$ and
$s_{-n}(x)\to-\infty$ for every $x\in J$. For a fixed $T>0$ the sets
\[
           \{x\in J\colon s_{-n}(x)<-T,\ s_n(x)>T\},\qquad n\ge1,
\]
are open in $J$, increase with $n$ and cover the compact arc $J$.
Hence one of them is equal to $J$. Thus both limits are uniform on
$J$, and (J2) follows from (K2).

\step{Condition \textup{(J3)}.}
By (J2) there is $N_1$ such that $a(F^j(x))=1$ for $x\in J$ and
$|j|\ge N_1$. Put $\tau_+(x)=s_{N_1}(x)-N_1$ and
$\tau_-(x)=s_{-N_1}(x)+N_1$. By \eqref{eq:times}, for every
$n\ge N_1$ and $x\in J$ we have
$s_{\pm n}(x)=\pm n+\tau_\pm(x)$, that is,
\begin{equation}\label{eq:offset}
     F^{\pm n}(x)=\Phi_{\tau_\pm(x)}(\Phi_{\pm n}(x)).
\end{equation}
Let $\eta>0$. The maps $(x,z)\mapsto\Phi_{\tau_\pm(x)}(z)$ are
uniformly continuous on $J\times S^d$. Hence there is $\delta>0$
such that
\[
   \dist\bigl(\Phi_{\tau_\pm(x)}(z),\Phi_{\tau_\pm(x')}(z')\bigr)<\eta
   \qquad\text{if }\dist(x,x')<\delta,\ \dist(z,z')<\delta .
\]
Let $\ell$ be the constant of (K3) and let $q$ be the least integer
greater than $\ell/\delta$. Fix $n\ge N_1$. By
Lemma~\ref{le:divide}, applied to the identity and to the maps
$\Phi_n$ and $\Phi_{-n}$, the arc $J$ can be divided into at most
$3q$ subarcs $I$ such that the diameters of $I$, $\Phi_n(I)$ and
$\Phi_{-n}(I)$ are less than $\delta$. By \eqref{eq:offset} we get
$\diam F^{\pm n}(I)<\eta$. The number $3q$ does not depend on $n$.
\end{proof}

The following proposition summarizes this section. Recall that
$\Phi$ is a flow on $S^d$ which rotates the great circle $C$ as in
(B1), and that $Z$ is a closed set disjoint from $C$. Condition
(F1) below says that every point outside $Z$ can be carried towards
$C$ along its trajectory, forwards or backwards, without meeting
$Z$. This is needed, because the map $F$ slows down near $Z$ and
its orbits cannot pass through $Z$.

\begin{proposition}\label{pr:flow}
Assume \textup{(B1)}, \textup{(B2)} and the following two
conditions.
\begin{enumerate}
\item[\rm (F1)] Every point $x\in S^d\setminus Z$ has
a semitrajectory disjoint from $Z$ along which
$\dist(\Phi_t(x),C)\to0$. Here $t\to+\infty$ for the positive
semitrajectory and $t\to-\infty$ for the negative one.
\item[\rm (F2)] Every nonempty open subset of $S^d$ contains the
endpoint $y$ of an arc adapted to the flow.
\end{enumerate}
Then there is a homeomorphism $G$ of $S^d$, isotopic to the identity
relative to $Z$, such that $\Fix(G)=Z$ and
$\overline{\orb_G(x)}=S^d$ for every $x\in S^d\setminus Z$. In the
symmetric case $G$ and the isotopy commute with the antipodal map.
\end{proposition}

\begin{proof}
Let $F$ be the homeomorphism of Lemma~\ref{le:time}. We check the
assumptions of Proposition~\ref{pr:circle}. The map $F$ fixes all
points of $Z$, so $F(Z)=Z$. Since $a=1$ on $C$, we have
$F(\xi)=R_1\xi$ for $\xi\in C$, an irrational rotation. Condition
(A3) follows from (F1) and Lemma~\ref{le:times}(b). By (F2) and
Lemma~\ref{le:flowarc} every nonempty open set contains the endpoint
of an admissible arc. Proposition~\ref{pr:circle} gives
a homeomorphism $G$ with all orbits outside $Z$ dense and an isotopy
from $F$ to $G$ which is the identity on $Z$. We precede it by the
isotopy of Lemma~\ref{le:time}. Finally, $G$ fixes all points of $Z$
and has no other fixed points, since the remaining orbits are dense.
\end{proof}

\section{Fixed points on a sphere of codimension two}
\label{sec:sphere}

In this section we prove the first theorem on prescribed sets of
fixed points, Theorem~\ref{th:marked}. It says that every nonempty
compact subset $Z$ of a sphere $S^{d-2}\subseteq S^d$ is the set of
fixed points of a homeomorphism of $S^d$ with all other orbits
dense. We apply Proposition~\ref{pr:flow} to the flow constructed
in Section~\ref{sec:basic}. The proof consists of two steps. First
we move the set $Z$ by a homeomorphism of $S^d$ into the sphere
$S_0$ defined below (Lemma~\ref{le:position}). Then we verify the
conditions (F1) and (F2) for the sets in this position
(Lemma~\ref{le:Zflow}). Removing one point of the sphere we obtain
the corresponding result for $\R^d$ (Corollary~\ref{co:affine}).

We recall the notation. The
sphere $S^d$, $d\ge3$, is the unit sphere of $\C\times\R^{d-1}$ and
$C$ is the great circle of the points $(\xi,0)$. The complement of
$C$ is the union of the planes $\iota_v(\C)$, $v\in S^{d-2}$, where
$\iota_v(w)=(w,v)/\sqrt{1+|w|^2}$. The origins of these planes form
the sphere
\[
      S_0=\{\iota_v(0)\colon v\in S^{d-2}\}
         =S^d\cap(\{0\}\times\R^{d-1}),
\]
which has codimension two in $S^d$ and contains the points
$P_\pm=\iota_{v_\pm}(0)$. The points outside $C$ and outside the
planes over $v_-$ and $v_+$ have the coordinates $(s,b,\theta)$
defined by \eqref{eq:line}, and the flow $\Phi$ translates the
coordinate $s$. In this section we take $c=1$ in \eqref{eq:line}.
By Lemma~\ref{le:traj}(c) the point $x(s,b,\theta)$ belongs to $S_0$
if and only if
\begin{equation}\label{eq:origin}
                           b=\tanh s .
\end{equation}

First we move the prescribed set to a convenient position. The
stationary points $P_-$ and $P_+$ of the flow are fixed by every map
of the form $x\mapsto\Phi_{a(x)}(x)$, so they have to belong to the
set of fixed points. This is why a set consisting of one point is
treated separately, in Theorem~\ref{th:Franks}.

\begin{lemma}\label{le:position}
Let $Z$ be a compact subset of a sphere $S^{d-2}\subseteq S^d$ which
has at least two points. There is a homeomorphism $k$ of $S^d$ such
that $k(Z)\subseteq S_0$ and $P_-,P_+\in k(Z)$.
\end{lemma}

\begin{proof}
Let $S^{d-2}=S^d\cap L$, where $L$ is a linear subspace of dimension
$d-1$. Take two different points $x,y\in Z$ and put $z_0=(x+y)/2$.
The point $z_0$ lies in the open unit ball, so every ray starting at
$z_0$ meets the sphere exactly once. Hence the map
\[
        \varrho(z)=\frac{z-z_0}{\norm{z-z_0}}
\]
is a homeomorphism of $S^d$. Since $z_0\in L$, it maps $S^d\cap L$
onto itself. The points $\varrho(x)$ and $\varrho(y)$ are antipodal.
Finally we apply an orthogonal map which takes $L$ onto
$\{0\}\times\R^{d-1}$ and the points $\varrho(x)$, $\varrho(y)$ to
$P_-$, $P_+$.
\end{proof}

The next lemma verifies the assumptions of
Proposition~\ref{pr:flow}.

\begin{lemma}\label{le:Zflow}
Let $c=1$ and let $Z$ be a compact subset of $S_0$ which contains
$P_-$ and $P_+$. Then the flow $\Phi$ of Lemma~\ref{le:flow}, the
circle $C$ and the set $Z$ satisfy \textup{(B1)}, \textup{(B2)},
\textup{(F1)} and \textup{(F2)}.
\end{lemma}

\begin{proof}
Conditions (B1) and (B2) hold by Lemma~\ref{le:flow}, since
$S_0\cap C=\varnothing$.

\step{Condition \textup{(F1)}.}
Let $x\notin Z$. If $x\in C$, there is nothing to prove. Let
$x=\iota_{v_+}(w)$. Then $w\ne0$, because $P_+\in Z$. The
trajectory of $x$ stays in the plane over $v_+$ outside its origin,
so it is disjoint from $S_0$, and $\dist(\Phi_t(x),C)\to0$ as
$t\to+\infty$ by Lemma~\ref{le:traj}(a). The plane over $v_-$ is
treated in the same way with $t\to-\infty$.

Now let $x$ have the coordinates $(s,b,\theta)$. Its trajectory
consists of the points $x(s',b,\theta)$, $s'\in\R$. By
\eqref{eq:origin} it meets $S_0$ only if $b$ is a real number with
$-1<b<1$, and then only at one point, for $s'=s_0$ with
$\tanh s_0=b$. If the trajectory is disjoint from $S_0$, we use
Lemma~\ref{le:traj}(b): the distance to $C$ tends to zero as
$t\to+\infty$ if $b\ne1$, and as $t\to-\infty$ if $b\ne-1$. If the
trajectory meets $S_0$, then $b\ne\pm1$ and the distance tends to
zero in both directions. If $s\ge s_0$, the positive semitrajectory
of $x$ is disjoint from $Z$. Indeed, it can meet $S_0$ only at $x$,
and $x\notin Z$. If $s<s_0$, we take the negative semitrajectory.

\step{Condition \textup{(F2)}.}
Let $U$ be a nonempty open set. By Lemma~\ref{le:arcs} there is
a point $y=x(s_*,b,\theta)\in U$ with $\Ima b\ne0$, and the shorter
great circle arc $J$ from $y$ to $e=R_{s_*}$ consists of $e$ and of
the points $x(s_*,b+r,\theta)$, $r\ge0$. These points have the same
coordinate $s_*$ and different coordinates $b+r$, so they lie on
different trajectories. The trajectories are nonperiodic by
Lemma~\ref{le:traj}(b), and they are disjoint from $S_0$ by
\eqref{eq:origin}, because $\Ima(b+r)\ne0$. This gives (K1).
Conditions (K2) and (K3) follow from Lemma~\ref{le:arcs}(c),(b),
since the arcs $\Phi_t(J)$ have lengths less than $\pi$.
\end{proof}

Now we can prove the theorem on fixed points in codimension two.

\begin{theorem}\label{th:marked}
Let $d\ge3$ and let $Z$ be a nonempty compact subset of a sphere
$S^{d-2}\subseteq S^d$. There is a homeomorphism $G$ of $S^d$,
isotopic to the identity relative to $Z$, such that
\[
     \Fix(G)=Z\qquad\text{and}\qquad
     \overline{\orb_G(x)}=S^d\quad\text{for every }x\in S^d\setminus Z .
\]
\end{theorem}

\begin{proof}
If $Z$ consists of one point, the assertion is contained in
Theorem~\ref{th:Franks}. Suppose that $Z$ has at least two points
and let $k$ be the homeomorphism of Lemma~\ref{le:position}. By
Lemma~\ref{le:Zflow} the assumptions of Proposition~\ref{pr:flow}
are satisfied for the set $k(Z)$. Let $G'$ and $(G'_t)$ be the
homeomorphism and the isotopy given by this proposition. Then
$G=k^{-1}G'k$ and the isotopy $(k^{-1}G'_tk)$ have the required
properties for $Z$.
\end{proof}

\begin{corollary}\label{co:affine}
Let $d\ge3$ and let $A$ be a closed subset of an affine subspace of
dimension $d-2$ in $\R^d$. There is a homeomorphism $f$ of $\R^d$,
isotopic to the identity relative to $A$, such that $\Fix(f)=A$ and
$\overline{\orb_f(x)}=\R^d$ for every $x\in\R^d\setminus A$.
\end{corollary}

\begin{proof}
We may assume that the affine subspace is a linear subspace $\Pi$.
Let $\pi_a\colon S^d\setminus\{a\}\to\R^d$ be the stereographic
projection. The set $\pi_a^{-1}(\Pi)\cup\{a\}$ is the intersection
of $S^d$ with the linear subspace spanned by $\Pi$ and $a$, that is,
a sphere $S^{d-2}\subseteq S^d$. The set $Z=\pi_a^{-1}(A)\cup\{a\}$
is compact, even if $A$ is unbounded or empty. Let $G$ be the
homeomorphism of Theorem~\ref{th:marked} for $Z$. The point $a$ is
fixed by $G$ and by the isotopy. We restrict them to
$S^d\setminus\{a\}$ and put $f=\pi_aG\pi_a^{-1}$.
\end{proof}

\section{Symmetric sets and the projective spaces}\label{sec:proj}

In this section we prepare the results for the projective space.
Recall that $\proj\colon S^d\to\RP^d$ is the natural projection and
that $\nrm(x)=x/\norm x$. A homeomorphism of $S^d$ which commutes
with the antipodal map induces a homeomorphism of $\RP^d$, and
a set $K\subseteq\RP^d$ corresponds to the symmetric set
$Z=\proj^{-1}(K)$. Hence we need an analogue of
Theorem~\ref{th:marked} for symmetric sets and for homeomorphisms
commuting with the antipodal map. This is Theorem~\ref{th:sym}.

We apply Proposition~\ref{pr:flow} in the symmetric case, so we need
flows which commute with the antipodal map. In odd dimensions $S^d$
is the unit sphere of a complex space and we use a flow induced by
a linear flow (Lemmas~\ref{le:linear} and~\ref{le:odd}). In even
dimensions we use this flow on the equator, which is a sphere of
odd dimension, and we extend it to the two hemispheres
(Lemmas~\ref{le:evenpos}, \ref{le:evenflow} and~\ref{le:even}). The
passage from $S^d$ to $\RP^d$ is made in Section~\ref{sec:finite}
(Lemma~\ref{le:descend}).

\subsection{Projective charts}
Let $\lambda$ be a nonzero linear functional on $\R^{d+1}$. The set
$\proj(\{x\in S^d\colon\lambda(x)\ne0\})$ is a \emph{projective
chart}. If $\lambda_1,\ldots,\lambda_d,\lambda$ is a basis of the
space of linear functionals, the functions $\lambda_i/\lambda$,
$i=1,\ldots,d$, identify the chart with $\R^d$. They are called
\emph{affine coordinates}. Two systems of affine coordinates on the
same chart differ by an affine isomorphism of $\R^d$.

\begin{lemma}\label{le:affine}
\begin{enumerate}
\item[\rm (a)] If $L$ is an invertible linear map of $\R^{d+1}$,
then $\nrm\circ L$ is a homeomorphism of $S^d$ which commutes with
the antipodal map.
\item[\rm (b)] Let $V$ and $V'$ be projective charts of $\RP^d$ with
affine coordinates and let $\Theta$ be an affine isomorphism of
$\R^d$. There is a homeomorphism $k$ of $S^d$ as in \textup{(a)}
such that the induced homeomorphism of $\RP^d$ maps $V$ onto $V'$
and is equal to $\Theta$ in the affine coordinates.
\end{enumerate}
\end{lemma}

\begin{proof}
(a) The inverse map is $\nrm\circ L^{-1}$.

(b) Let the coordinates on $V$ and $V'$ be given by
$\lambda_1,\ldots,\lambda_d,\lambda$ and by
$\lambda'_1,\ldots,\lambda'_d,\lambda'$, and let
$\Theta(x)=Ax+\beta$. There is a unique linear map $L$ such that
\[
   \lambda'_i\circ L=\sum_{j=1}^dA_{ij}\lambda_j+\beta_i\lambda
   \quad(1\le i\le d),\qquad \lambda'\circ L=\lambda .
\]
It is invertible, because the functionals on the right hand sides
form a basis. We put $k=\nrm\circ L$.
\end{proof}

\subsection{A linear flow}
For $b=(b_1,\ldots,b_\ell)\in\C^\ell$ and $t\in\R$ put
\[
   (T_tb)_k=\sum_{q=0}^{k-1}\frac{t^q}{q!}\,b_{k-q},\qquad
   \text{that is,}\qquad
   T_tb=\bigl(b_1,\ b_2+tb_1,\ b_3+tb_2+\tfrac12t^2b_1,\ \ldots\bigr).
\]
Thus $T_tb$ is the solution of the linear system $\dot b_1=0$,
$\dot b_k=b_{k-1}$ for $k\ge2$. We use the same notation for tuples
of any length. For a tuple of length one $T_t$ is the identity. By $E$ we denote the last coordinate vector of the
space in question. As before, $R_t=\exp(2\pi\ii\alpha t)$ with
$\alpha$ irrational. On the unit sphere $S^{2\ell-1}$ of $\C^\ell$
we define
\begin{equation}\label{eq:linear}
       \Lambda_t(b)=R_t\,\nrm(T_tb)=R_t\frac{T_tb}{\norm{T_tb}} .
\end{equation}

The entries of $T_tb$ are polynomials in $t$, and the last entry
has the highest degree. Hence after the normalization every
trajectory tends to the circle spanned by the last coordinate
vector, both as $t\to+\infty$ and as $t\to-\infty$. The factor $R_t$
rotates this circle.

\begin{lemma}\label{le:linear}
Let $\ell\ge1$.
\begin{enumerate}
\item[\rm (a)] The maps $T_t$ are complex linear,
$T_{s+t}=T_sT_t$, $T_0=\id$ and $T_tE=E$.
\item[\rm (b)] If $b_i$ is the first nonzero entry of
$b\in\C^\ell$, then
\begin{equation}\label{eq:leading}
       \nrm(T_tb)\ \longrightarrow\
            (\pm1)^{\ell-i}\frac{b_i}{|b_i|}\,E
                  \qquad\text{as }t\to\pm\infty .
\end{equation}
\item[\rm (c)] The formula \eqref{eq:linear} defines a flow
$\Lambda$ on $S^{2\ell-1}$ which commutes with the antipodal map.
The great circle $C=\{\xi E\colon|\xi|=1\}$ is invariant,
$\Lambda_t(\xi E)=R_t\xi E$, and $\dist(\Lambda_t(b),C)\to0$ as
$t\to\pm\infty$ for every $b\in S^{2\ell-1}$.
\end{enumerate}
\end{lemma}

\begin{proof}
(a) The map $T_t$ is the exponential of $tQ$, where
$Q(b_1,\ldots,b_\ell)=(0,b_1,\ldots,b_{\ell-1})$, and $QE=0$.

(b) The entry $(T_tb)_k$ vanishes for $k<i$, and for $k\ge i$ it is
a polynomial in $t$ of degree $k-i$ with the leading coefficient
$b_i/(k-i)!$. Hence the last entry dominates the other ones as
$|t|\to\infty$.

(c) Since $T_s$ is linear and commutes with the multiplication by
$R_t$, the normalizing factors cancel and
$\Lambda_s\Lambda_t=\Lambda_{s+t}$. The remaining assertions follow
from (a) and (b).
\end{proof}

\subsection{Odd dimensions}
Let $d=2m+1$, $m\ge1$. We regard $S^d$ as the unit sphere of
$\C^{m+1}$ and write its points as $x=(z,w_1,\ldots,w_m)$. We use
the flow $\Lambda$ of \eqref{eq:linear} with $\ell=m+1$ and
$b=(z,w_1,\ldots,w_m)$. The first two entries of $T_tb$ are $z$ and
$w_1+tz$. Since the normalization and the rotation $R_t$ multiply
both entries by the same number, the set $\{z\ne0\}$ is invariant
and on this set the flow acts by
\begin{equation}\label{eq:quotient}
                  \frac{w_1}{z}\longmapsto\frac{w_1}{z}+t .
\end{equation}
Thus $w_1/z$ is a coordinate in which the flow is a translation
along the real axis. The prescribed set will be placed in the set
$\{z\ne0,\ w_1=0\}$, which is met by every trajectory at most once.

\begin{lemma}\label{le:odd}
Let $d=2m+1\ge3$ and let $Z\subseteq S^d$ be a closed set, possibly
empty, such that $-Z=Z$ and
\begin{equation}\label{eq:oddpos}
        z\ne0\quad\text{and}\quad w_1=0\qquad\text{on }Z .
\end{equation}
Then the flow $\Lambda$, the circle $C=\{\xi E\colon|\xi|=1\}$ and
the set $Z$ satisfy \textup{(B1)}, \textup{(B2)}, \textup{(F1)} and
\textup{(F2)} in the symmetric case.
\end{lemma}

\begin{proof}
Conditions (B1) and (B2) follow from Lemma~\ref{le:linear}(c),
since $z=0$ on $C$.

\step{Condition \textup{(F1)}.}
By Lemma~\ref{le:linear}(c) the distance to $C$ tends to zero along
both semitrajectories of every point. A trajectory in $\{z=0\}$ is
disjoint from $Z$. By \eqref{eq:quotient} a trajectory in
$\{z\ne0\}$ meets the set $\{w_1=0\}$ at most once. Indeed, if $q$
is the value of $w_1/z$ at a point, then on the trajectory of this
point the quotient vanishes only at the time $t=-q$, and only if
$q$ is real. Hence for every $x\notin Z$ one of its semitrajectories
is disjoint from $Z$.

\step{Condition \textup{(F2)}.}
Let $U$ be a nonempty open set. Choose
$y=(z,w_1,\ldots,w_m)\in U$ with $z\ne0$ and
$h=\Ima(w_1/z)\ne0$, and put
\[
      e=\operatorname{sign}(h)\,\ii\,\frac{z}{|z|}\,E\in C .
\]
Let $J$ be the shorter great circle arc from $y$ to $e$. By
Lemma~\ref{le:great}(a) its points other than $e$ are the points
$\nrm(y+re)$, $r\ge0$. At these points $z\ne0$, the real part of
$w_1/z$ is the same as at $y$, and the imaginary part of $w_1/z$ is
equal to $h$ if $m\ge2$ and to $h+\operatorname{sign}(h)r/|z|$ if
$m=1$. Thus the imaginary part does not vanish. The same holds on
$-J$, because the quotient $w_1/z$ does not change under the
antipodal map. By \eqref{eq:quotient} the imaginary part of $w_1/z$
is constant along trajectories. Hence the trajectories of the
points of $J\cup(-J)$ other than $\pm e$ are disjoint from $Z$, and
they are nonperiodic. Moreover, the flow changes the real part of
$w_1/z$ by $t$, so it can take one of these points to another one
only for $t=0$. The arcs $J$ and $-J$ are disjoint: their endpoints
on $C$ are antipodal, and at the remaining points the first
coordinate is a positive multiple of $z$ on $J$ and a negative
multiple of $z$ on $-J$. This gives (K1).

Since $T_te=e$, we have
$\Lambda_t(\nrm(y+re))=\nrm(R_tT_ty+rR_te)$. Thus $\Lambda_t(J)$ is
the shorter great circle arc from $\Lambda_t(y)$ to
$\Lambda_t(e)=R_te$, and (K3) holds. By \eqref{eq:leading}, after
removing the rotation $R_t$ the endpoint $\Lambda_t(y)$ tends to
$(\pm1)^m(z/|z|)E$ as $t\to\pm\infty$. These limits are
perpendicular to $e$ in the real plane of $C$. Hence
$\norm{\Lambda_t(y)+\Lambda_t(e)}\to\sqrt2$ and
$\dist(\Lambda_t(y),C)\to0$. Now (K2) follows from
Lemma~\ref{le:great}(b) with $\gamma=1$.
\end{proof}

\begin{remark}\label{rem:division}
In this example one fixed division of the arc $J$ does not work for
all iterates, which explains the form of condition (J3). Let $d=3$,
$y=\nrm(1,\ii)$ and $e=(0,\ii)$. After removing the rotation, the
image of the point $\nrm(1,\ii(1+r))$ under $\Lambda_j$ is
$\nrm(1,\ii(1+r)+j)$. For every fixed $r$ it tends to $(0,1)$ as
$j\to+\infty$, while the endpoint stays at $(0,\ii)$. Thus the last
piece of any fixed division eventually has an image of diameter
greater than one.
\end{remark}

\begin{remark}\label{rem:oddcompact}
In Lemma~\ref{le:odd} we may take $Z=\varnothing$.
Proposition~\ref{pr:flow} then gives a minimal homeomorphism of
$S^d$ which commutes with the antipodal map, for every odd $d\ge3$.
It induces a minimal homeomorphism of $\RP^d$. This is a direct
proof of the statement of Example~\ref{ex:FH} for homeomorphisms.
\end{remark}

\subsection{Even dimensions: the coordinates}
A sphere of even dimension is not the unit sphere of a complex
space. Moreover, every homeomorphism of such a sphere which is
isotopic to the identity has a fixed point
(Theorem~\ref{th:degree}), so the flow must have stationary points.
We shall use the linear flow on the equator and extend it to the
two hemispheres in such a way that the centres of the hemispheres
are the only stationary points.

Let $d=2m$, $m\ge2$. Now $S^d$ is the unit sphere of
$\C^m\times\R$. The points with the last coordinate equal to zero
form the equator, which we identify with the unit sphere of $\C^m$.
On the equator we use the flow $\Lambda$ of \eqref{eq:linear} with
$\ell=m$ and the circle $C=\{\xi E\colon|\xi|=1\}$. The two open
hemispheres are parametrized by
\[
    \kappa_\sigma(w)=\frac{(w,\sigma)}{\sqrt{1+\norm w^2}},
        \qquad w\in\C^m,\quad\sigma\in\{1,-1\}.
\]
We have $-\kappa_\sigma(w)=\kappa_{-\sigma}(-w)$. A sequence
$\kappa_\sigma(w^{(n)})$ converges to a point $\xi$ of the equator
if and only if $\norm{w^{(n)}}\to\infty$ and
$\nrm(w^{(n)})\to\xi$. The set $\proj(\kappa_1(\C^m))$ is
a projective chart with the affine coordinates $w\in\C^m=\R^d$. We
write
\[
    w=(w_0,\widehat w),\qquad\widehat w=(w_1,\ldots,w_{m-1}) .
\]

First we describe the position of the prescribed set. The three
conditions in \eqref{eq:position} below will be used as follows.
The centres $\kappa_{\pm1}(0)$ of the hemispheres will be
stationary points of the flow, so they have to belong to the
prescribed set. The equation $w_1=-w_0$ will imply that
a trajectory meets the set at most once (see \eqref{eq:mark}). The
last condition says that the set meets $\{w_0=0\}$, which will be
invariant, only at the centre.

\begin{lemma}\label{le:evenpos}
Let $d=2m\ge4$ and let $K$ be a nonempty compact subset of an
affine subspace of dimension $d-2$ of a projective chart of
$\RP^d$. There is a homeomorphism $k$ of $S^d$, commuting with the
antipodal map, such that
\[
   k(\proj^{-1}(K))=\{\kappa_1(w)\colon w\in K_0\}\cup
                \{\kappa_{-1}(-w)\colon w\in K_0\},
\]
where $K_0\subseteq\C^m$ is a compact set with the following
properties:
\begin{equation}\label{eq:position}
     0\in K_0,\qquad w_1=-w_0\ \text{ on }K_0,\qquad
     \text{if }w\in K_0\text{ and }w_0=0,\text{ then }w=0 .
\end{equation}
\end{lemma}

\begin{proof}
Let $\Pi$ be the affine subspace containing $K$. Fix a point
$o\in\Pi$ and choose $u\in K$ with the largest distance from $o$ in
the affine coordinates. For every $x\in K$, $x\ne u$, we have
\[
    2\langle u-o,x-u\rangle
         =\norm{x-o}^2-\norm{u-o}^2-\norm{x-u}^2<0 .
\]
The set $\Pi_0=\{w\in\C^m\colon w_1=-w_0\}$ is a real linear
subspace of dimension $d-2$. Choose an affine isomorphism of $\Pi$
onto $\Pi_0$ which takes $u$ to $0$ and, if $u\ne o$, takes the
function $x\mapsto\langle u-o,x-u\rangle$ to $\Rea w_0$. It extends
to an affine isomorphism $\Theta$ of $\R^d$ onto $\C^m$. Let $k$ be
the homeomorphism of Lemma~\ref{le:affine}(b) for $\Theta$ and for
the chart $\proj(\kappa_1(\C^m))$, and let $K_0=\Theta(K)$. Then
$0\in K_0\subseteq\Pi_0$ and $\Rea w_0<0$ for every $w\in K_0$,
$w\ne0$.
\end{proof}

Notice that the three conditions in \eqref{eq:position} are
preserved if $w$ is replaced by $-w$.

\subsection{Even dimensions: the flow}
Each trajectory with $w_0\ne0$ will meet the set $\{|w_0|=1\}$
exactly once, and we use this set as a section. For $s\in\R$,
$\theta\in\C$ with $|\theta|=1$ and $b\in\C^{m-1}$ we put
\begin{equation}\label{eq:cross}
     W(s,\theta,b)=R_s\begin{cases}
       (\ee^s\theta,\ \ee^{-s}T_sb),& s\le0,\\[2pt]
       \ee^s\,T_s(\theta,b), &s\ge0.
       \end{cases}
\end{equation}
In the first line $T_s$ acts on the tuple $b$ of length $m-1$, and
in the second line on the tuple $(\theta,b)$ of length $m$. The two
formulas agree for $s=0$. The first entry of $W(s,\theta,b)$ is
$R_s\ee^s\theta$ in both cases. Hence $s=\log|w_0|$, and for a fixed
$s$ the linear maps in \eqref{eq:cross} are invertible. Thus
$(s,\theta,b)\mapsto W(s,\theta,b)$ is a homeomorphism onto
$\{w\in\C^m\colon w_0\ne0\}$. The first two entries of
$w=W(s,\theta,b)$ are
\begin{equation}\label{eq:four}
       w_0=R_s\ee^s\theta,\qquad
       w_1=R_s\begin{cases}
         \ee^{-s}b_1,&s\le0,\\
         \ee^s(b_1+s\theta),&s\ge0.
       \end{cases}
\end{equation}
For $m=2$ these are all the entries. We define
\begin{equation}\label{eq:evenflow}
 \begin{aligned}
 \Phi_t(\kappa_\sigma(W(s,\theta,b)))
            &=\kappa_\sigma(W(s+t,\theta,b)),\\
 \Phi_t(\kappa_\sigma(w))&=\kappa_\sigma(\ee^{-t}R_tT_tw)
            \qquad\text{if }w_0=0,\\
 \Phi_t(\xi)&=\Lambda_t(\xi)\qquad\text{for }\xi\text{ in the equator}.
 \end{aligned}
\end{equation}

Let us describe this flow in a hemisphere $\kappa_\sigma(\C^m)$.
Its centre $\kappa_\sigma(0)$ is a stationary point. The points of
the invariant set $\{w_0=0\}$ tend to the centre as $t\to+\infty$,
and the points with $w_0\ne0$ and $b=0$ tend to the centre as
$t\to-\infty$. In the other direction of time these trajectories
approach the circle $C$, and all other trajectories approach $C$ in
both directions. This is the content of the following lemma.

\begin{lemma}\label{le:evenflow}
The formulas \eqref{eq:evenflow} define a flow $\Phi$ on $S^d$ which
commutes with the antipodal map. The points $\kappa_1(0)$ and
$\kappa_{-1}(0)$ are fixed and $\Phi_t(\xi E)=R_t\xi E$ for
$\xi E\in C$. Moreover, the following holds.
\begin{enumerate}
\item[\rm (a)] If $x=\kappa_\sigma(W(s,\theta,b))$, then
$\dist(\Phi_t(x),C)\to0$ as $t\to+\infty$. If in addition $b\ne0$,
the same holds as $t\to-\infty$.
\item[\rm (b)] If $x=\kappa_\sigma(w)$ with $w_0=0$ and $w\ne0$,
then $\dist(\Phi_t(x),C)\to0$ as $t\to-\infty$.
\item[\rm (c)] If $x$ lies in the equator, then
$\dist(\Phi_t(x),C)\to0$ as $t\to\pm\infty$.
\end{enumerate}
\end{lemma}

\begin{proof}
The flow law holds on each of the invariant sets $\{w_0\ne0\}$,
$\{w_0=0\}$ and on the equator. The antipodal map changes
$(\sigma,s,\theta,b)$ to $(-\sigma,s,-\theta,-b)$. Since
$W(s,-\theta,-b)=-W(s,\theta,b)$ and the maps
$w\mapsto\ee^{-t}R_tT_tw$ and $\Lambda_t$ are odd, the flow commutes
with it. Let $w'$ denote the
image of $w$ at time $t$, that is,
$\Phi_t(\kappa_\sigma(w))=\kappa_\sigma(w')$.

\step{Continuity inside the hemispheres.}
The continuity is clear on the open set $\{w_0\ne0\}$. If
$s\le0$ and $s+t\le0$, then by \eqref{eq:cross}
\[
     w'=R_t\bigl(\ee^tw_0,\ \ee^{-t}T_t\widehat w\bigr).
\]
As $w_0\to0$, this tends to $\ee^{-t}R_tT_t(0,\widehat w)$,
uniformly for bounded $t$ and $\widehat w$. This agrees with the
second line of \eqref{eq:evenflow}.

\step{Continuity at the equator.}
Put $\lambda=\ee^{|s+t|-|s|}$ if $w_0\ne0$, where $s=\log|w_0|$,
and $\lambda=\ee^{-t}$ if $w_0=0$. Then
$\ee^{-|t|}\le\lambda\le\ee^{|t|}$. We claim that for every $T>0$
there is a constant $C_T$ such that
\begin{equation}\label{eq:edge}
       w'=\lambda R_tT_tw+D,\qquad
                   \norm{D}\le C_T\qquad\text{for }|t|\le T .
\end{equation}
Indeed, in both lines of \eqref{eq:cross} the contribution of $b$
is $\ee^{|s|}R_sT_s(0,b)$, so we can write
$W(s,\theta,b)=\ee^{|s|}R_sT_s(0,b)+A_s(\theta)$. Since
$T_{s+t}=T_tT_s$, we get
\[
    D=A_{s+t}(\theta)-\lambda R_tT_tA_s(\theta).
\]
Thus $D$ depends continuously on $t$ and $w_0\ne0$ only. It vanishes
if $s\ge0$ and $s+t\ge0$, in particular for $|w_0|\ge\ee^T$. As
$w_0\to0$ we have
$D=\ee^sR_{s+t}\bigl(\ee^t(\theta,0)-\ee^{-t}T_t(\theta,0)\bigr)\to0$.
This gives the bound by compactness. For $w_0=0$ we have $D=0$.

Now let $\norm w\to\infty$ and $\nrm(w)\to\xi$, with $|t|\le T$.
Since $\norm{T_tw}\ge\norm w/\norm{T_{-t}}$ and
$\lambda\ge\ee^{-T}$, the formula \eqref{eq:edge} gives
$\norm{w'}\to\infty$ and $\nrm(w')-R_t\nrm(T_t\nrm(w))\to0$. Hence
$\kappa_\sigma(w')$ approaches $\Lambda_t(\xi)$, also when $t$
varies.

\step{The trajectories.}
(a) For $s\ge0$ we have $\norm{W(s,\theta,b)}\ge\ee^s$ and
$\nrm(W(s,\theta,b))=R_s\nrm(T_s(\theta,b))$. By
\eqref{eq:leading} the distance of this point to $C$ tends to zero
as $s\to+\infty$. Let $b\ne0$ and let $b_i$ be its first nonzero
entry. For $s\le0$ we have
$\norm{W(s,\theta,b)}\ge\ee^{-s}|b_i|$, and the first entry
$R_s\ee^s\theta$ tends to zero. By \eqref{eq:leading} applied to $b$
the distance to $C$ tends to zero as $s\to-\infty$.

(b) Here $w'=\ee^{-t}R_tT_tw$. If $w_i$ is the first nonzero entry
of $w$, then $\norm{w'}\ge\ee^{-t}|w_i|\to\infty$ as $t\to-\infty$,
and we use \eqref{eq:leading} again.

(c) This is Lemma~\ref{le:linear}(c).
\end{proof}

\subsection{Even dimensions: the trajectories and the arcs}
The following lemma verifies the assumptions of
Proposition~\ref{pr:flow}.

\begin{lemma}\label{le:even}
Let $d=2m\ge4$, let $K_0\subseteq\C^m$ be a compact set satisfying
\eqref{eq:position} and let
\[
   Z=\{\kappa_1(w)\colon w\in K_0\}\cup
                \{\kappa_{-1}(-w)\colon w\in K_0\}.
\]
Then the flow $\Phi$ of Lemma~\ref{le:evenflow}, the circle
$C=\{\xi E\colon|\xi|=1\}$ and the set $Z$ satisfy \textup{(B1)},
\textup{(B2)}, \textup{(F1)} and \textup{(F2)} in the symmetric
case.
\end{lemma}

\begin{proof}
The set $Z$ is compact, $-Z=Z$, and $Z$ is contained in the open
hemispheres, so it is disjoint from $C$. Thus (B1) and (B2) hold by
Lemma~\ref{le:evenflow}.

\step{The points of $Z$ on a trajectory.}
Let $\kappa_\sigma(w)\in Z$ and $w\ne0$. By \eqref{eq:position} we
have $w_0\ne0$ and $w_1=-w_0$. Let $w=W(s,\theta,b)$. Substituting
$w_1=-w_0$ in \eqref{eq:four} we obtain
\begin{equation}\label{eq:mark}
     -\frac{b_1}{\theta}=g(s),\quad
     g(s)=\begin{cases} \ee^{2s},&s\le0,\\ 1+s,&s\ge0. \end{cases}
     \qquad
     \vcenter
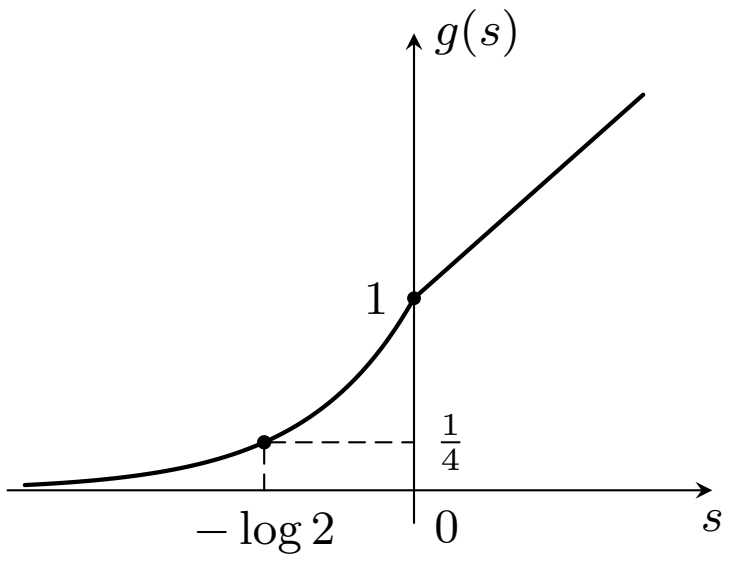
{\hbox{\begin{tikzpicture}[x=1.43cm,y=1.27cm,>=stealth,
        font=\footnotesize,line cap=round]
       \draw[->] (-1.88,0)--(1.38,0) node[below] {$s$};
       \draw[->] (0,-.17)--(0,2.38) node[right] {$g(s)$};
       \draw[densely dashed,thin] ({-ln(2)},0)--({-ln(2)},.25)--(0,.25);
       \draw[thick,domain=-1.8:0,samples=61] plot (\x,{exp(2*\x)});
       \draw[thick] (0,1)--(1.06,2.06);
       \fill (0,1) circle(1.3pt) node[left=1pt] {$1$};
       \fill ({-ln(2)},.25) circle(1.35pt);
       \node[right] at (0,.25) {$\tfrac14$};
       \node[below] at ({-ln(2)},0) {$-\log 2$};
       \node[below right] at (0,0) {$0$};
     \end{tikzpicture}}}
\end{equation}
The function $g$ is positive and strictly increasing, and
$b_1/\theta$ is constant along the trajectory. Hence a trajectory
in $\{w_0\ne0\}$ meets $Z$ at most once, and if it meets $Z$, then
$-b_1/\theta$ is a positive real number. For instance, the point
$(w_0,w_1)=(\frac12,-\frac12)$ in the chart of $\RP^4$ gives
$s=-\log2$ and $b_1/\theta=-\frac14$.

\step{Condition \textup{(F1)}.}
Let $x\notin Z$. If $x$ lies in the equator, its trajectory is
disjoint from $Z$ and we use Lemma~\ref{le:evenflow}(c). If
$x=\kappa_\sigma(w)$ with $w_0=0$, then $w\ne0$ and the trajectory
of $x$ stays in the set $\{w_0=0,\ w\ne0\}$, which is disjoint from
$Z$ by \eqref{eq:position}. We use Lemma~\ref{le:evenflow}(b). Let
$x=\kappa_\sigma(W(s,\theta,b))$. If the positive semitrajectory of
$x$ is disjoint from $Z$, we use Lemma~\ref{le:evenflow}(a).
Otherwise the trajectory meets $Z$, so $b_1\ne0$ by
\eqref{eq:mark}. Since it meets $Z$ only once and $x\notin Z$, the
negative semitrajectory of $x$ is disjoint from $Z$. The distance
to $C$ tends to zero along it by
Lemma~\ref{le:evenflow}(a).

\step{Condition \textup{(F2)}.}
Let $U$ be a nonempty open set. Choose a point
$y=\kappa_\sigma(W(s_*,\theta,b))\in U$ with
$\Ima(b_1/\theta)\ne0$. Let $E'$ be the last coordinate vector of
$\C^{m-1}$. Since $T_{s_*}$ fixes the last coordinate vector, in
both cases of \eqref{eq:cross} we have
\[
    W(s_*,\theta,b+r\theta E')
       =W(s_*,\theta,b)+r\,\ee^{|s_*|}R_{s_*}\theta E,\qquad r\ge0 .
\]
Let $e=R_{s_*}\theta E\in C$. As in the proof of
Lemma~\ref{le:arcs}(a), the shorter great circle arc $J$ from $y$
to $e$ consists of $e$ and of the points
$y_r=\kappa_\sigma(W(s_*,\theta,b+r\theta E'))$, $r\ge0$. The
quotient $b_1/\theta$ changes by $r$ if $m=2$ and does not change
if $m\ge3$. In both cases its imaginary part does not vanish, so by
\eqref{eq:mark} the trajectories of the points $y_r$ are disjoint
from $Z$. They are nonperiodic and pairwise distinct, because the
points $y_r$ have the same coordinate $s_*$. The arc $-J$ without
its endpoint $-e$ lies in the other hemisphere and has the same
properties. Thus $J\cap(-J)=\varnothing$. The open hemispheres
are invariant, so no trajectory meets both $J\setminus\{e\}$ and
$(-J)\setminus\{-e\}$. This gives (K1). Recall that the endpoints
$e$ and $-e$ lie on the same trajectory and are not considered in
(K1).

By \eqref{eq:evenflow} the arc $\Phi_t(J)$ is obtained in the same
way with $s=s_*+t$ in place of $s_*$. Thus it is the shorter great
circle arc from $\Phi_t(y)$ to $R_s\theta E$, and (K3) holds. After
removing the rotation $R_s$, the endpoint $\Phi_t(y)$ tends to
\[
             \theta E\quad\text{as }s\to+\infty,\qquad
             (-1)^{m-2}\frac{b_1}{|b_1|}\,E\quad\text{as }s\to-\infty,
\]
by \eqref{eq:leading}. Since $b_1/\theta$ is not real, none of
these limits is opposite to $\theta E$. Hence
$\norm{\Phi_t(y)+\Phi_t(e)}$ is bounded away from zero for large
$|t|$, and (K2) follows from Lemma~\ref{le:great}(b).
\end{proof}

\subsection{The theorem for symmetric sets}
Now we are ready to prove the second theorem on prescribed sets of
fixed points. Recall that $\proj\colon S^d\to\RP^d$ is the natural
projection.

\begin{theorem}\label{th:sym}
Let $d\ge3$, let $K$ be a nonempty compact subset of an affine
subspace of dimension $d-2$ of a projective chart of $\RP^d$, and
let $Z=\proj^{-1}(K)$. There is a homeomorphism $G$ of $S^d$,
isotopic to the identity relative to $Z$, such that
\[
     \Fix(G)=Z\qquad\text{and}\qquad
     \overline{\orb_G(x)}=S^d\quad\text{for every }x\in S^d\setminus Z .
\]
Moreover, $G$ and all the maps of the isotopy commute with the
antipodal map.
\end{theorem}

\begin{proof}
\step{The case of odd $d$.}
Let $d=2m+1$. The set $\proj(\{\Rea z\ne0\})$ is a projective chart
of $\RP^d$ with the affine coordinates given by $\Ima z/\Rea z$ and
by the real and imaginary parts of $w_i/\Rea z$, $i=1,\ldots,m$. In
this chart the equation $w_1=0$ defines an affine subspace of
dimension $d-2$. By Lemma~\ref{le:affine}(b) there is
a homeomorphism $k$ of $S^d$, commuting with the antipodal map,
such that $z\ne0$ and $w_1=0$ on $k(Z)$. By Lemma~\ref{le:odd} the
assumptions of Proposition~\ref{pr:flow} are satisfied for the set
$k(Z)$ in the symmetric case.

\step{The case of even $d$.}
Let $d=2m$. Let $k$ and $K_0$ be as in Lemma~\ref{le:evenpos}. By
Lemma~\ref{le:even} the assumptions of Proposition~\ref{pr:flow}
are satisfied for the set $k(Z)$ in the symmetric case.

\step{Conclusion.}
In both cases Proposition~\ref{pr:flow} gives a homeomorphism $G'$
and an isotopy $(G'_t)$ from the identity to $G'$ relative to
$k(Z)$, commuting with the antipodal map, such that $\Fix(G')=k(Z)$
and all other orbits of $G'$ are dense. Then $G=k^{-1}G'k$ and the
isotopy $(k^{-1}G'_tk)$ have the required properties.
\end{proof}

\section{Finite and countable sets}\label{sec:finite}

In this section we collect the results of the previous sections.
We prove Theorems~A and~B and justify Table~\ref{tab:finite}. The
section consists of four parts. First we show that a countable
compact subset of $S^d$ or of $\RP^d$ can be moved by
a homeomorphism into a great circle or into a straight line of
a projective chart, respectively (Lemma~\ref{le:line}). Thus
Theorems~\ref{th:marked} and~\ref{th:sym} can be applied to such
sets. Then we prove Theorem~\ref{th:closed}, which contains
Theorem~A and the last statement of Theorem~B. Next we give three
lemmas on the non-existence of minimal homeomorphisms, which
together with Theorem~A justify all entries of
Table~\ref{tab:finite} (Theorem~\ref{th:table}). Finally, we prove
the remaining part of Theorem~B, which concerns countable sets that
are not closed.

\subsection{The position of a countable compact set}
In order to apply Theorems~\ref{th:marked} and~\ref{th:sym} we have
to move the prescribed set into a sphere of codimension two, or
into an affine subspace of codimension two of a projective chart.
For a finite set this is possible by Lemma~\ref{le:push}. For
countable compact sets we use the following lemma. For an extension
theorem for countable compact subsets of the sphere see
A.~Georgakopoulos \cite[Theorem~1.1]{Georg}.

\begin{lemma}\label{le:line}
Let $d\ge3$ and let $A$ be a nonempty countable compact subset of
$M$, where $M=S^d$ or $M=\RP^d$. There is a homeomorphism $k$ of
$M$ such that
\begin{enumerate}
\item[\rm (a)] if $M=S^d$, then $k(A)$ is contained in a great
circle, hence in a sphere $S^{d-2}\subseteq S^d$,
\item[\rm (b)] if $M=\RP^d$, then $k(A)$ is contained in a straight
line of a projective chart, hence in an affine subspace of
dimension $d-2$ of this chart.
\end{enumerate}
\end{lemma}

\begin{proof}
If $A$ is finite, the assertion follows from Lemma~\ref{le:push}.
In general we argue as follows. We use twice the fact that for
a countable family of proper linear subspaces of $\R^n$ there is
a vector which belongs to none of them. Indeed, each of them
contains the vector $(1,t,\ldots,t^{n-1})$ for only finitely many
$t$.

\step{Step 1. A chart.}
If $M=S^d$, choose a point $a\notin A$ and use the stereographic
projection $\pi_a$. If $M=\RP^d$, choose a projective chart
containing $A$. This is possible: the chart defined by the
functional $x\mapsto\langle n,x\rangle$ contains the point
$\proj(x)$ if and only if $\langle n,x\rangle\ne0$, so we have to
avoid countably many hyperplanes of vectors $n$. In both cases we
obtain a countable compact set $A_0\subseteq\R^d$.

\step{Step 2. A graph.}
Choose a unit vector $u$ such that $\langle u,x-y\rangle\ne0$ for
all pairs of different points $x,y\in A_0$. After a rotation of
$\R^d$ we may assume that $u$ is the first coordinate vector. The
projection of $A_0$ onto the first axis is injective, hence it is
a homeomorphism onto a compact set $L\subseteq\R$. Thus $A_0$ is the
graph of a continuous map $\varphi\colon L\to\R^{d-1}$. By the
Tietze extension theorem $\varphi$ extends to a bounded continuous
map $\varphi\colon\R\to\R^{d-1}$. The homeomorphism
\[
                       (t,x)\longmapsto(t,x-\varphi(t))
\]
of $\R\times\R^{d-1}$ takes $A_0$ into the first coordinate axis.

\step{Step 3. The extension.}
The map of Step~2 and its inverse move every point by a bounded
distance. Hence, if a sequence of points tends to infinity, the
images tend to infinity and have the same limiting directions. It
follows that the map extends to a homeomorphism of $S^d$ fixing
$a$, and to a homeomorphism of $\RP^d$ which is the identity
outside the chart. The rotation used in Step~2 also extends in both
cases. On the sphere the first coordinate axis together with the
point $a$ corresponds to a great circle. Since $d\ge3$, a great
circle is contained in a sphere $S^{d-2}\subseteq S^d$, and a line
is contained in an affine subspace of dimension $d-2$.
\end{proof}

The next lemma allows us to pass from the sphere to the projective
space.

\begin{lemma}\label{le:descend}
Let $K\subseteq\RP^d$ and $Z=\proj^{-1}(K)$. Let $G$ be
a homeomorphism of $S^d$ and $(G_t)$ an isotopy from the identity
to $G$ relative to $Z$, all commuting with the antipodal map. Then
the formula
\[
            f(\proj(x))=\proj(G(x))
\]
defines a homeomorphism $f$ of $\RP^d$ which is isotopic to the
identity relative to $K$. If $\overline{\orb_G(x)}=S^d$ for every
$x\notin Z$, then $\Fix(f)=K$ and $\overline{\orb_f(x)}=\RP^d$ for
every $x\in\RP^d\setminus K$.
\end{lemma}

\begin{proof}
The map $f$ is well defined, because $G(-x)=-G(x)$, and it is
continuous, because $\proj$ is a quotient map. Its inverse is
induced by $G^{-1}$. In the same way the maps $G_t$ induce an
isotopy, since the product of $\proj$ with the identity of $[0,1]$
is an open map, hence a quotient map. The points of $K$ are fixed
during the isotopy. The orbit of $\proj(x)$ under $f$ is the image
of the orbit of $x$ under $G$, so it is dense if $x\notin Z$. In
particular, $f$ has no fixed points outside $K$.
\end{proof}

\subsection{Closed countable sets}
Now we are ready to prove the main result on prescribed sets of
fixed points. We recall that the condition \eqref{eq:main} for
a homeomorphism $f$ of $M$ and a set $A\subseteq M$ reads
\[
        \Fix(f)=A\qquad\text{and}\qquad
        \overline{\orb_f(x)}=M\quad\text{for every }x\in M\setminus A .
\]

\begin{theorem}\label{th:closed}
Let $d\ge3$ and let $M$ be one of the spaces $\R^d$, $S^d$,
$\RP^d$. Let $A$ be a closed countable subset of $M$, possibly
empty if $M=\R^d$ and nonempty otherwise. Then there is
a homeomorphism $f$ of $M$, isotopic to the identity relative to
$A$, which satisfies \eqref{eq:main}. In particular, the restriction
of $f$ to $M\setminus A$ is a minimal homeomorphism of
$M\setminus A$.
\end{theorem}

\begin{proof}
\step{Step 1. The sphere.}
Let $M=S^d$. The set $A$ is nonempty, countable and compact. By
Lemma~\ref{le:line}(a) there is a homeomorphism $k$ of $S^d$ such
that $k(A)$ is contained in a sphere $S^{d-2}\subseteq S^d$. By
Theorem~\ref{th:marked} there are a homeomorphism $G'$ of $S^d$ and
an isotopy $(G'_t)$ from the identity to $G'$ relative to $k(A)$
such that $\Fix(G')=k(A)$ and all other orbits of $G'$ are dense.
Then $f=k^{-1}G'k$ and the isotopy $(k^{-1}G'_tk)$ have the
required properties.

\step{Step 2. The Euclidean space.}
Let $M=\R^d$ and let $\pi_a\colon S^d\setminus\{a\}\to\R^d$ be the
stereographic projection. The set $A'=\pi_a^{-1}(A)\cup\{a\}$ is
nonempty, countable and compact, even if $A$ is unbounded or empty.
Let $G$ be the homeomorphism of $S^d$ obtained in Step~1 for $A'$.
The point $a$ is fixed by $G$ and by all the maps of the isotopy.
We restrict them to $S^d\setminus\{a\}$ and put
$f=\pi_aG\pi_a^{-1}$. The orbits of $f$ outside $A$ are dense in
$\R^d$ and $\Fix(f)=A$.

\step{Step 3. The projective space.}
Let $M=\RP^d$. By Lemma~\ref{le:line}(b) there is a homeomorphism
$k$ of $\RP^d$ such that $K=k(A)$ is contained in an affine subspace
of dimension $d-2$ of a projective chart. Let $Z=\proj^{-1}(K)$. By
Theorem~\ref{th:sym} there are a homeomorphism $G$ of $S^d$ and an
isotopy from the identity to $G$ relative to $Z$, commuting with
the antipodal map, such that all orbits of $G$ outside $Z$ are
dense. By Lemma~\ref{le:descend} the map $G$ induces
a homeomorphism $f'$ of $\RP^d$, isotopic to the identity relative
to $K$, which satisfies \eqref{eq:main} for $K$. Then $f=k^{-1}f'k$
has the required properties for $A$.

\step{Step 4. Minimality.}
By \eqref{eq:main} the set $M\setminus A$ is invariant and every
orbit contained in it is dense in $M$, hence in $M\setminus A$. By
Lemma~\ref{le:minimal} the restriction of $f$ is minimal.
\end{proof}

\begin{proof}[Proof of Theorem~A]
A finite set is closed and countable. Thus Theorem~A is a special
case of Theorem~\ref{th:closed}. Notice that for finite sets the
proof uses only Lemma~\ref{le:push} to place the set $A$.
\end{proof}

\begin{proof}[Proof of Corollary~\ref{co:ulam}]
We apply Theorem~A to $M=\R^d$ with $A=\varnothing$ and with
$A=\{0\}$. This case was also proved directly in
Theorem~\ref{th:Franks}.
\end{proof}

\subsection{The remaining entries of Table~\ref{tab:finite}}
\label{sec:table}
In order to justify Table~\ref{tab:finite} we need three lemmas on
the non-existence of minimal homeomorphisms. The first one concerns
dimension one. Notice that $\RP^1$ is homeomorphic to the circle.

\begin{lemma}\label{le:dimone}
Let $M$ be one of the spaces $\R$, $S^1$, $\RP^1$ and let $A$ be
a closed countable subset of $M$, nonempty if $M\ne\R$. Then
$M\setminus A$ admits no minimal homeomorphism.
\end{lemma}

\begin{proof}
Every component of $M\setminus A$ is homeomorphic to an open
interval. Suppose that $f$ is a minimal homeomorphism of
$M\setminus A$. Let $x$ be a point of a component $I$. The set
$\orb_f(x)\cap I$ is dense in $I$. Since $f$ permutes the
components, $f^n(x)\in I$ if and only if $f^n(I)=I$. The integers
$n$ with this property form a subgroup $k\Z$ of $\Z$, and $k>0$,
since one point is not dense in $I$. Thus $\orb_f(x)\cap I$ is the
orbit of $x$ under the homeomorphism $g=f^k|_I$ of the interval $I$.
It is the union of the orbits of $x$ and $g(x)$ under $g^2$, which
is increasing. An orbit of an increasing homeomorphism of an
interval is a point or a strictly monotone sequence indexed by
$\Z$, so it has at most two accumulation points. Hence the closure
of the union of two such orbits is countable, and the union is not
dense in $I$, a contradiction.
\end{proof}

The second lemma concerns compact manifolds of even dimension.

\begin{lemma}\label{le:evencompact}
Let $d\ge2$ be even. Every homeomorphism of $S^d$ has an orbit
consisting of at most two points, and every continuous map of
$\RP^d$ into itself has a fixed point. In particular, $S^d$ and
$\RP^d$ admit no minimal homeomorphisms.
\end{lemma}

\begin{proof}
We use Theorem~\ref{th:degree}. Since $d$ is even, a continuous map
of $S^d$ without fixed points has degree $-1$. If $f$ is
a homeomorphism of $S^d$, then $\deg(f)\deg(f^{-1})=1$, so
$\deg(f)=\pm1$ and $\deg(f^2)=1$. Thus $f^2$ has a fixed point $x$,
and $\{x,f(x)\}$ is an orbit of $f$.

Let $f$ be a continuous map of $\RP^d$ into itself and let $G$ be
a lift of $f\circ\proj$, which exists by Theorem~\ref{th:lift}(a).
Suppose that $G(x)\ne x$ and $G(x)\ne-x$ for every $x\in S^d$. Then
both $G$ and its composition with the antipodal map have no fixed
points, so both have degree $-1$. On the other hand, the degree of
the composition is $-\deg(G)=1$, a contradiction. Hence
$G(x)=\pm x$ for some $x$, and $f(\proj(x))=\proj(x)$.
\end{proof}

The third lemma reduces the punctured projective plane to the
punctured sphere.

\begin{lemma}\label{le:rp2}
Let $A$ be a nonempty finite subset of $\RP^2$. Then
$\RP^2\setminus A$ admits no minimal homeomorphism.
\end{lemma}

\begin{proof}
Suppose that $f$ is a minimal homeomorphism of $\RP^2\setminus A$.

\step{Step 1. The extension.}
We claim that $f$ extends to a homeomorphism $\bar f$ of $\RP^2$
with $\bar f(A)=A$. Let $a\in A$ and let $D_1\supseteq D_2\supseteq
\cdots$ be a base of open discs about $a$ whose closures contain no
other point of $A$. The sets $\overline{f(D_n\setminus\{a\})}$ are
compact and connected, so their intersection $\Omega$ is nonempty,
compact and connected. If a sequence $x_n\to a$ had images
$f(x_n)$ converging to a point $q\notin A$, then
$x_n=f^{-1}(f(x_n))$ would converge to $f^{-1}(q)\notin A$, which
is impossible. Hence $\Omega\subseteq A$, and $\Omega$ consists of
one point $a'$. We put $\bar f(a)=a'$. By compactness $f(x)\to a'$
as $x\to a$, so $\bar f$ is continuous. We extend $f^{-1}$ in the
same way. The two compositions of the extensions are equal to the
identity on a dense set, hence everywhere.

\step{Step 2. The lift.}
By Lemma~\ref{le:lifthomeo} there is a homeomorphism $G$ of $S^2$
such that $\proj\circ G=\bar f\circ\proj$ and $G(-x)=-G(x)$. Let
$Y=S^2\setminus\proj^{-1}(A)$. Then $G(Y)=Y$. We claim that the
restriction of $G$ to $Y$ is minimal. Let $D\subseteq Y$ be
a nonempty invariant set which is closed in $Y$. The set
$D\cap(-D)$ is closed in $Y$, invariant and symmetric. Its image
under $\proj$ is closed in $\RP^2\setminus A$ and invariant under
$f$. If $D\cap(-D)\ne\varnothing$, then by the minimality of $f$
this image is equal to $\RP^2\setminus A$, hence $D\cap(-D)=Y$ and
$D=Y$. If $D\cap(-D)=\varnothing$, we apply the same argument to
$D\cup(-D)$ and obtain $D\cup(-D)=Y$. Then $Y$ is the union of two
disjoint nonempty closed sets, which is impossible, since the
sphere with finitely many points removed is connected.

\step{Step 3. Conclusion.}
The set $\proj^{-1}(A)$ is finite and nonempty. Thus the minimal
homeomorphism $G|_Y$ of $S^2\setminus\proj^{-1}(A)$ contradicts
Theorem~\ref{th:LCY}.
\end{proof}

Now we can state and prove the result presented in
Table~\ref{tab:finite}.

\begin{theorem}\label{th:table}
Let $d\ge1$, let $M$ be one of the spaces $\R^d$, $S^d$, $\RP^d$
and let $A\subseteq M$ be a finite set, possibly empty.
\begin{enumerate}
\item[\rm (a)] If $A\ne\varnothing$ or $M=\R^d$, then
$M\setminus A$ admits a minimal homeomorphism if and only if
$d\ge3$.
\item[\rm (b)] The manifolds $S^d$ and $\RP^d$ admit minimal
homeomorphisms if and only if $d$ is odd.
\end{enumerate}
\end{theorem}

\begin{proof}
(a) For $d\ge3$ the existence follows from Theorem~A. For $d=1$
there is no minimal homeomorphism by Lemma~\ref{le:dimone}. Let
$d=2$. If $M=S^2$, we use Theorem~\ref{th:LCY}. If $M=\R^2$, then by
\eqref{eq:stereo} the space $\R^2\setminus A$ is homeomorphic to the
sphere $S^2$ with a nonempty finite set removed, and we use
Theorem~\ref{th:LCY} again. For $A=\varnothing$ this is the theorem
of Brechner and Mauldin \cite[Theorem~5]{BM}. If $M=\RP^2$, we use
Lemma~\ref{le:rp2}.

(b) For even $d$ there is no minimal homeomorphism by
Lemma~\ref{le:evencompact}. For $d=1$ both spaces are circles, and
an irrational rotation is minimal by Theorem~\ref{th:rotation}. For
odd $d\ge3$ minimal diffeomorphisms exist by Theorem~\ref{th:FH}
and Example~\ref{ex:FH}. On p.~42 of \cite{FH} the case of free
actions is credited to an earlier announcement of A.~Katok. Another
proof for homeomorphisms is given in Remark~\ref{rem:oddcompact}.
\end{proof}

\subsection{Countable sets}
It remains to prove Theorem~B. The necessary condition follows from
a simple observation on local compactness.

\begin{lemma}\label{le:locus}
Let $A$ be a subset of a manifold $M$ such that $X=M\setminus A$ is
dense in $M$. The set of all points of $X$ which have no compact
neighbourhood in $X$ is equal to $X\cap\overline A$. This set is
closed in $X$ and invariant under every homeomorphism of $X$.
\end{lemma}

\begin{proof}
A point of $X\setminus\overline A$ has a compact neighbourhood in
$M$ which is disjoint from $A$. Conversely, let $K\subseteq X$ be
a compact neighbourhood of $x$ in $X$. Take an open set
$U\subseteq M$ with $x\in U$ and $U\cap X\subseteq K$. The set $K$
is closed in $M$ and $U\cap X$ is dense in $U$, so $U\subseteq K$.
Thus $U$ is disjoint from $A$ and $x\notin\overline A$. The set is
invariant, because it is described in terms of the topology of
$X$.
\end{proof}

For the sufficient condition we need the fact that two countable
dense subsets of a connected manifold can be carried onto each
other by a homeomorphism (cf.\ R.~Bennett
\cite[Theorem~3]{Bennett}). We give the argument in a form which
allows us to keep a closed set fixed. Recall that $D$ denotes the
complete metric of Lemma~\ref{le:metric}.

\begin{lemma}\label{le:countable}
Let $M$ be a compact connected manifold without boundary of
positive dimension and let $B\subseteq M$ be a closed set. For any
two countable dense subsets $P$ and $Q$ of $M\setminus B$ there is
a homeomorphism $h$ of $M$ which fixes every point of $B$ and
satisfies $h(P)=Q$.
\end{lemma}

\begin{proof}
We may assume that $B\ne M$. Fix a metric on $M$ and enumerate the
points of $P$ and of $Q$. We construct homeomorphisms $h_j$,
$j\ge0$, fixing all points of $B$, and finite sets
$P_0\subseteq P_1\subseteq\cdots$ in $P$ such that $h_j$ maps $P_j$
into $Q$ and $h_{j}=h_{j-1}$ on $P_{j-1}$. Let $h_0=\id$ and
$P_0=\varnothing$. Suppose that $h_{j-1}$ and $P_{j-1}$ are defined
and put $Q_{j-1}=h_{j-1}(P_{j-1})$.

If $j$ is odd, let $p$ be the first point of $P\setminus P_{j-1}$
and let $c=h_{j-1}(p)$. Choose a coordinate ball $V$ about $c$,
disjoint from $B$ and from $Q_{j-1}$, such that $V$ and
$h_{j-1}^{-1}(V)$ have diameters less than $2^{-j}$. Choose a point
$q\in Q\cap V$. If $j$ is even, let $q$ be the first point of
$Q\setminus Q_{j-1}$. Choose a ball $V$ about $q$ as above and
a point $p\in P\setminus P_{j-1}$ with $c=h_{j-1}(p)\in V$. This is
possible, because a dense set remains dense after removing finitely
many points.

In both cases Lemma~\ref{le:push} gives a homeomorphism $\psi$ of
$M$, equal to the identity outside $V$, with $\psi(c)=q$. We put
$h_j=\psi h_{j-1}$ and $P_j=P_{j-1}\cup\{p\}$. Then $h_j(p)=q$, and
$h_j=h_{j-1}$ on $P_{j-1}$, since $Q_{j-1}$ is disjoint from $V$.
The maps $h_j$ and $h_{j-1}$ differ only at points whose images
under both maps lie in $V$, and their inverses differ only at
points of $V$, where both values lie in $h_{j-1}^{-1}(V)$. Hence
$D(h_j,h_{j-1})<2^{-j}$.

By Lemma~\ref{le:metric}(a) the sequence $(h_j)$ converges to
a homeomorphism $h$. It fixes all points of $B$, and $h=h_j$ on
$P_j$. The odd steps exhaust $P$ and the even steps exhaust $Q$.
Hence $h(P)=Q$.
\end{proof}

Now we are ready to prove Theorem~B. For the convenience of the
reader we repeat its statement.

\begin{thmb}
Let $M$ be one of the spaces $\R^d$, $S^d$, $\RP^d$ and let
$A\subseteq M$ be a nonempty countable set.
\begin{enumerate}
\item[\rm (i)] If $d=1$, then $M\setminus A$ admits a minimal
homeomorphism if and only if $A$ is dense in $M$.
\item[\rm (ii)] If $d\ge3$, then $M\setminus A$ admits a minimal
homeomorphism if and only if $A$ is closed or dense in $M$.
\end{enumerate}
Moreover, if $d\ge3$ and $A$ is closed, then there is
a homeomorphism $f$ of $M$, isotopic to the identity relative to
$A$, which satisfies \eqref{eq:main}.
\end{thmb}

\begin{proof}
Let $X=M\setminus A$. Since $A$ is countable, $X$ is dense in $M$.

\step{Step 1. Necessity.}
Suppose that $X$ admits a minimal homeomorphism. By
Lemma~\ref{le:locus} the set $X\cap\overline A$ is closed in $X$
and invariant. It is nonempty if $A$ is not closed, and it is
different from $X$ if $A$ is not dense. Hence $A$ is closed or
dense. If $d=1$, a closed set $A$ is excluded by
Lemma~\ref{le:dimone}, so $A$ is dense.

\step{Step 2. Closed sets, $d\ge3$.}
If $A$ is closed and $d\ge3$, the existence of $f$ and the last
statement of the theorem are contained in
Theorem~\ref{th:closed}.

\step{Step 3. Dense sets.}
Suppose that $A$ is dense in $M$ and $d=1$ or $d\ge3$. If
$M=\R^d$, we replace $M$ by its one-point compactification $S^d$
and $A$ by $A\cup\{\infty\}$. This does not change $X$. Thus we may
assume that $M$ is $S^d$ or $\RP^d$. We choose a homeomorphism $f$
of $M$ and a countable dense set $A_0$ with $f(A_0)=A_0$ such that
all orbits outside $A_0$ are dense in $M$. For $d=1$ let $f$ be an
irrational rotation of the circle and $A_0$ one of its orbits
(Theorem~\ref{th:rotation}). For $d\ge3$ let $f$ be
a homeomorphism given by Theorem~A with exactly one fixed point
$a_0$, and let $A_0=\{a_0\}\cup\orb_f(x)$ for some $x\ne a_0$.

By Lemma~\ref{le:countable} with $B=\varnothing$ there is
a homeomorphism $h$ of $M$ with $h(A_0)=A$. The homeomorphism
$g=hfh^{-1}$ satisfies $g(A)=A$, hence $g(X)=X$, and every orbit of
$g$ contained in $X$ is dense in $M$. Since such an orbit is
a subset of $X$, it is dense in $X$. Thus $g|_X$ is a minimal
homeomorphism of $X$.
\end{proof}

Let us emphasize that for a dense set $A$ the homeomorphism $g$
constructed in Step~3 only preserves the set $A$. It cannot fix all
points of $A$, since a homeomorphism which fixes every point of
a dense set is the identity. Moreover, for $M=\R^d$ the map $g$ is
a homeomorphism of the sphere $S^d$ which preserves the set
$A\cup\{\infty\}$, and it need not fix the point $\infty$. Thus in
this case only the restriction $g|_X$ is considered, and $g$ need
not be a homeomorphism of $\R^d$.

\subsection*{Formalization}
The accompanying Lean~4 code contains formal proofs of Theorems~A
and~B, which follow the constructions of
Sections~\ref{sec:approx}--\ref{sec:finite}. The proofs given in
this paper do not depend on the formalization.

\subsection*{Use of AI tools}
Artificial intelligence tools assisted in developing and checking
the proofs, drafting the manuscript and writing the Lean code.

\end{document}